\documentclass[11pt]{amsart}

\usepackage{amsfonts}
\usepackage{mathrsfs}
\usepackage{amscd}
\usepackage{amsmath}
\usepackage{amssymb}
\usepackage{latexsym}
\usepackage{lscape}
\usepackage{xypic}
\usepackage{comment}
\usepackage{amscd}
\usepackage{wasysym}  
\usepackage{stmaryrd}  
\usepackage{tikz} 
\usepackage{mathdots}
\usetikzlibrary{matrix,arrows}
\usepackage{appendix}
\usepackage{geometry}
\usepackage[nice]{nicefrac}
\usepackage{dsfont}
\usepackage{thmtools}

\usepackage{amsthm}

\theoremstyle{plain}

\usepackage[]{overpic}

\usepackage[pagebackref,hyperindex,linktocpage=true]{hyperref}
\hypersetup{
    colorlinks,
    linkcolor={red!50!black},
    citecolor={blue!50!black},
    urlcolor={blue!80!black}
}

\usepackage{color}

\newcommand{\cb}{\color{blue}}

\newcommand{\cg}{\color{green}}

\newcommand{\red}{\textcolor{red}}

\newtheorem{thm}{Theorem}[section]

\newtheorem{prop}[thm]{Proposition}
\newtheorem{lem}[thm]{Lemma}

\newtheorem{lem-def}[thm]{Lemma-Definition}
\newtheorem{cor}[thm]{Corollary}

\newtheorem{thmx}{Theorem}

\theoremstyle{definition}

\newtheorem{rmk}[thm]{Remark}
\newtheorem{dfn}[thm]{Definition}

\numberwithin{equation}{section}

\newcommand{\nc}{\newcommand}

\nc{\on}{\operatorname}
\nc{\fraka}{{\mathfrak a}} \nc{\bba}{{\mathbf a}}
\nc{\frakb}{{\mathfrak b}}
\nc{\frakc}{{\mathfrak c}}
\nc{\frakd}{{\mathfrak d}}
\nc{\frake}{{\mathfrak e}}
\nc{\frakf}{{\mathfrak f}}
\nc{\frakg}{{\mathfrak g}}
\nc{\frakh}{{\mathfrak h}}
\nc{\fraki}{{\mathfrak i}}
\nc{\frakj}{{\mathfrak j}}
\nc{\frakk}{{\mathfrak k}}
\nc{\frakl}{{\mathfrak l}}
\nc{\frakm}{{\mathfrak m}}
\nc{\frakn}{{\mathfrak n}}
\nc{\frako}{{\mathfrak o}}
\nc{\frakp}{{\mathfrak p}}
\nc{\frakq}{{\mathfrak q}}
\nc{\frakr}{{\mathfrak r}}
\nc{\fraks}{{\mathfrak s}}
\nc{\frakt}{{\mathfrak t}}
\nc{\fraku}{{\mathfrak u}}
\nc{\frakv}{{\mathfrak v}}
\nc{\frakw}{{\mathfrak w}}
\nc{\frakx}{{\mathfrak x}}
\nc{\fraky}{{\mathfrak y}}
\nc{\frakz}{{\mathfrak z}}
\nc{\frakA}{{\mathfrak A}}
\nc{\frakB}{{\mathfrak B}}
\nc{\frakC}{{\mathfrak C}}
\nc{\frakD}{{\mathfrak D}}
\nc{\frakE}{{\mathfrak E}}
\nc{\frakF}{{\mathfrak F}}
\nc{\frakG}{{\mathfrak G}}
\nc{\frakH}{{\mathfrak H}}
\nc{\frakI}{{\mathfrak I}}
\nc{\frakJ}{{\mathfrak J}}
\nc{\frakK}{{\mathfrak K}}
\nc{\frakL}{{\mathfrak L}}
\nc{\frakM}{{\mathfrak M}}
\nc{\frakN}{{\mathfrak N}}
\nc{\frakO}{{\mathfrak O}}
\nc{\frakP}{{\mathfrak P}}
\nc{\frakQ}{{\mathfrak Q}}
\nc{\frakR}{{\mathfrak R}}
\nc{\frakS}{{\mathfrak S}}
\nc{\frakT}{{\mathfrak T}}
\nc{\frakU}{{\mathfrak U}}
\nc{\frakV}{{\mathfrak V}}
\nc{\frakW}{{\mathfrak W}}
\nc{\frakX}{{\mathfrak X}}
\nc{\frakY}{{\mathfrak Y}}
\nc{\frakZ}{{\mathfrak Z}}
\nc{\bbA}{{\mathbb A}}
\nc{\bbB}{{\mathbb B}}
\nc{\bbC}{{\mathbb C}}
\nc{\bbD}{{\mathbb D}}
\nc{\bbE}{{\mathbb E}}
\nc{\bbF}{{\mathbb F}} \nc{\bbf}{{\mathbf f}}
\nc{\bbG}{{\mathbb G}}
\nc{\bbH}{{\mathbb H}}
\nc{\bbI}{{\mathbb I}}
\nc{\bbJ}{{\mathbb J}}
\nc{\bbK}{{\mathbb K}}
\nc{\bbL}{{\mathbb L}}
\nc{\bbM}{{\mathbb M}}
\nc{\bbN}{{\mathbb N}}
\nc{\bbO}{{\mathbb O}}
\nc{\bbP}{{\mathbb P}}
\nc{\bbQ}{{\mathbb Q}}
\nc{\bbR}{{\mathbb R}}
\nc{\bbS}{{\mathbb S}}
\nc{\bbT}{{\mathbb T}}
\nc{\bbU}{{\mathbb U}}
\nc{\bbV}{{\mathbb V}}
\nc{\bbW}{{\mathbb W}}
\nc{\bbX}{{\mathbb X}}
\nc{\bbY}{{\mathbb Y}}
\nc{\bbZ}{{\mathbb Z}}
\nc{\calA}{{\mathcal A}}
\nc{\calB}{{\mathcal B}}
\nc{\calC}{{\mathcal C}}
\nc{\calD}{{\mathcal D}}
\nc{\calE}{{\mathcal E}}
\nc{\calF}{{\mathcal F}}
\nc{\calG}{{\mathcal G}}
\nc{\calH}{{\mathcal H}}
\nc{\calI}{{\mathcal I}}
\nc{\calJ}{{\mathcal J}}
\nc{\calK}{{\mathcal K}}
\nc{\calL}{{\mathcal L}}
\nc{\calM}{{\mathcal M}}
\nc{\calN}{{\mathcal N}}
\nc{\calO}{{\mathcal O}}
\nc{\calP}{{\mathcal P}}
\nc{\calQ}{{\mathcal Q}}
\nc{\calR}{{\mathcal R}}
\nc{\calS}{{\mathcal S}}
\nc{\calT}{{\mathcal T}}
\nc{\calU}{{\mathcal U}}
\nc{\calV}{{\mathcal V}}
\nc{\calW}{{\mathcal W}}
\nc{\calX}{{\mathcal X}}
\nc{\calY}{{\mathcal Y}}
\nc{\calZ}{{\mathcal Z}}

\nc{\scrA}{{\mathscr A}}
\nc{\scrB}{{\mathscr B}}
\nc{\scrR}{{\mathscr R}}

\nc{\bnu}{{\bar{ \nu}}}

\nc{\olO}{\bar{\calO}}

\nc{\al}{{\alpha}} 
\nc{\be}{{\beta}}
\nc{\ga}{{\gamma}} \nc{\Ga}{{\Gamma}}
 \nc{\hGa}{\hat{\Gamma}}
\nc{\ve}{{\varepsilon}} 
\nc{\la}{{\lambda}} \nc{\La}{{\Lambda}}
\nc{\om}{\omega} \nc{\Om}{\Omega} 
\nc{\sig}{{\sigma}} \nc{\Sig}{{\Sigma}}

\nc{\tnb}{\psi_{\rm tame}}
\nc{\oM}{\overline{{M}}}
\nc{\op}{{\on{op}}}
\nc{\ad}{{\on{ad}}}
\nc{\alg}{{\on{alg}}}
\nc{\Ad}{{\on{Ad}}}
\nc{\Adm}{{\on{Adm}}} \nc{\aff}{{\on{af}}}
\nc{\Aut}{{\on{Aut}}}
\nc{\Bun}{{\on{Bun}}}
\nc{\cha}{{\on{char}}}
\nc{\der}{{\on{der}}}
\nc{\Der}{{\on{Der}}}
\nc{\diag}{{\on{diag}}}
\nc{\End}{{\on{End}}}
\nc{\Fl}{{\calF\!\ell}}
\nc{\Tr}{{\on{Transp}}}
\nc{\TR}{{\calT\!\calR}}
\nc{\Gal}{{\on{Gal}}}
\nc{\Gr}{{\on{Gr}}}
\nc{\rH}{{\on{H}}}
\nc{\Hom}{{\on{Hom}}}
\nc{\IC}{{\on{IC}}}
\nc{\id}{{\on{id}}}
\nc{\Id}{{\on{Id}}}
\nc{\ind}{{\on{ind}}}
\nc{\Ind}{{\on{Ind}}}
\nc{\Lie}{{\on{Lie}}}
\nc{\Pic}{{\on{Pic}}}
\nc{\pr}{{\on{pr}}}
\nc{\Res}{{\on{Res}}}
\nc{\res}{{\on{res}}} \nc{\Sat}{{\on{Sat}}}
\nc{\s}{{\on{sc}}}
\nc{\drv}{{\on{der}}}
\nc{\sgn}{{\on{sgn}}}
\nc{\Spec}{{\on{Spec}}}\nc{\Spf}{\on{Spf}} 
\nc{\Sph}{\on{Sph}}
\nc{\St}{{\on{St}}}
\nc{\tr}{{\on{tr}}}
\nc{\Mod}{{\mathrm{-Mod}}}
\nc{\Hilb}{{\on{Hilb}}} 
\nc{\Ext}{{\on{Ext}}} 
\nc{\vs}{{\on{Vec}}}
\nc{\ev}{{\on{ev}}}
\nc{\nO}{{\breve{\calO}}}
\nc{\tS}{{\tilde{S}}}
\nc{\spe}{{\on{sp}}}
\nc{\loc}{{\on{loc}}}

\nc{\nscrR}{{\mathscr{R}^{\on{nr}}}}

\nc{\GL}{{\on{GL}}}
\nc{\U}{{\on{U}}}
\nc{\Gl}{\on{Gl}} 
\nc{\GSp}{{\on{GSp}}}
\nc{\gl}{{\frakg\frakl}}
\nc{\SL}{{\on{SL}}} 
\nc{\SU}{{\on{SU}}} 
\nc{\SO}{{\on{SO}}}
\nc{\PGL}{{\on{PGL}}}

\nc{\Conv}{{\on{Conv}}}
\nc{\Rep}{{\on{Rep}}}
\nc{\Dom}{{\on{Dom}}}
\nc{\act}{{\on{act}}}
\nc{\nr}{{\on{nr}}}
\nc{\ctf}{{\on{ctf}}}

\nc{\str}{{\on{-}}} 
\nc{\os}{{\bar{s}}}
\nc{\oeta}{{\bar{\eta}}}

\nc{\hookto}{\hookrightarrow}
\nc{\longto}{\longrightarrow}
\nc{\leftto}{\leftarrow}
\nc{\onto}{\twoheadrightarrow}
\nc{\lonto}{\twoheadleftarrow}

\nc{\uG}{{\underline{G}}}
\nc{\uA}{{\underline{A}}}
\nc{\uS}{{\underline{S}}}
\nc{\uT}{{\underline{T}}}
\nc{\uM}{{\underline{M}}}
\nc{\uP}{{\underline{P}}}
\nc{\uB}{{\underline{B}}}
\nc{\uN}{{\underline{N}}}

\nc{\ucG}{{\underline{\calG}}}
\nc{\ucA}{{\underline{\calA}}}
\nc{\ucS}{{\underline{\calS}}}
\nc{\ucT}{{\underline{\calT}}}
\nc{\ucM}{{\underline{\calM}}}
\nc{\ucP}{{\underline{\calP}}}
\nc{\ucN}{{\underline{\calN}}}

\nc{\bF}{{\breve{F}}}

\nc{\oFl}{{\overline{\Fl}}} 
\nc{\bU}{{\overline{U}}}
\nc{\tGr}{{\tilde{\Gr}}}
\nc{\cGr}{\calG\! r}
\nc{\oGr}{\overline{\on{Gr}}} 
\nc{\ocGr}{\overline{\calG\! r}}
\nc{\co}{{\colon}}
\nc{\sch}[1]{(Sch/{#1})}
\nc{\HypLoc}[1]{HypLoc({#1})}

\nc{\ohtimes}{\stackrel{!}{\otimes}}
\nc{\boxtilde}{\widetilde{\boxtimes}}
\nc{\vstar}{{\varhexstar}}

\nc{\Div}{\on{Div}}

\nc{\bslash}{\backslash}
\nc{\algQl}{{\bar{\bbQ}_\ell}}
\nc{\sF}{{\bar{F}}}
\nc{\nF}{{\breve{F}}}
\nc{\nW}{{W^{\on{nr}}}}
\nc{\sk}{{\bar{k}}}
\nc{\cont}{\on{c}}
\nc{\Supp}{\on{Supp}}
\nc{\blt}{\bullet}  
\nc{\dom}{\on{dom}}
\nc{\scon}{{\on{sc}}} 
\nc{\Affine}{\on{Aff}} 
\nc{\nscrA}{\mathscr{A}^{\on{nr}}} 
\nc{\nfraka}{{\bbf^{\on{nr}}}}
\nc{\ran}{{\rangle}}
\nc{\lan}{{\langle}}
\nc{\bk}{{\bar{k}}}
\nc{\tF}{{\tilde{F}}}
\nc{\sS}{{\bar{S}}}
\nc{\LG}{{^\text{L}\hspace{-0.04cm}G}}
\nc{\LL}{{^\text{L}\hspace{-0.07cm}L}}

\nc{\pot}[1]{ [\hspace{-0,5mm}[ {#1} ]\hspace{-0,5mm}] }
\nc{\rpot}[1]{ (\hspace{-0,7mm}( {#1} )\hspace{-0,7mm}) }

\nc{\defined}{\hspace{0.1cm}\stackrel{\text{\tiny \rm def}}{=}\hspace{0.1cm}}

\begin{document}

\title[Hecke Algebras as Polynomial Rings]{Hecke Algebras as Polynomial Rings}
\author[T.\,J.\,Haines \and Shenghao Li]{by Thomas J. Haines \and Shenghao Li}

\address{Department of Mathematics, University of Maryland, College Park, MD 20742-4015, DC, USA}
\email{tjh@umd.edu}
\address{Department of Mathematics, University of Maryland, College Park, MD 20742-4015, DC, USA}
\email{shenghao@umd.edu}



\thanks{\iffalse {\it 2010 Mathematics Subject Classification} 14G35(???????).\fi Research of T.H. and S.L.~partially supported by NSF DMS-2200873. Disclaimer: Any opinions, findings, and conclusions or recommendations expressed in this material are those of the authors and do not necessarily reflect the views of the National Science Foundation.}

\begin{abstract}
We address the question of when a spherical Hecke algebra of a quasisplit $p$-adic group $G$ with connected center is a free polynomial algebra over the spherical Hecke algebra of its center. We prove that this is the case for all such quasisplit groups that satisfy mild hypotheses (which hold, for example, whenever the center is an induced torus). Moreover, we prove that the polynomial generators can be taken to be certain twisted characters of highest weight irreducible representations of the inertia-invariant dual group of $G$.
\end{abstract}



\maketitle

\setcounter{tocdepth}{1}
\tableofcontents
\setcounter{section}{0}

\thispagestyle{empty}

\section{Introduction}

\subsection{Background}

Let $G$ be a connected reductive group over a nonarchimedean local field $F$, and let $Z$ denote the center of $G$.
In what follows we paraphrase questions raised by Rapoport at the outset of his forthcoming joint work with G\"{o}rtz and He (\cite{GHR26+}).
\begin{itemize}
\item[(QI)] Assuming $Z$ is connected, is the spherical Hecke algebra of $G(F)$ isomorphic to a free polynomial algebra over the spherical Hecke algebra of $Z(F)$?
\item[(QII)] How canonical is such a presentation?
\end{itemize}
To these we add a related question:
\begin{itemize}
\item[(QIII)] Can the variables appearing in the polynomial ring presentation be chosen to have a precise meaning in terms of irreducible highest weight representations?
\end{itemize}

In this paper, we will address all three questions, for all quasisplit groups $G$ which satisfy some mild hypotheses (see hypotheses (A) and (B) in section \ref{Galois_prelim_sec}).  These hypotheses are satisfied, for example, whenever $Z$ is an induced torus. Our results apply to all $F$-quasisplit groups, even wildly ramified groups. 

The prototype for the kind of structure we will uncover is the Pittie-Steinberg Theorem \cite{St75}.  Via the Satake isomorphism, this provides a description of the spherical Hecke algebra for a split adjoint group $G = G_{\rm ad}$ over $F$. Let $\hat{G}_{\rm sc}$ be the simply connected complex dual group for $G_{\rm ad}$. Let $K_{\rm ad} \subset G_{\rm ad}$ be a special maximal parahoric subgroup, see e.g.\,\cite{HR08, HaRo10}. Let $\mathbb C[\hat{G}_{\rm sc}/\!\!/ \hat{G}_{\rm sc}]$ be the ring of functions on the adjoint quotient of $\hat{G}_{\rm sc}$, that is, the ring of functions on the semisimple $\hat{G}_{\rm sc}$-conjugacy classes in $\hat{G}_{\rm sc}$. Fix any choice of Borel pair $\hat{B}_{\rm sc} \supset \hat{T}_{\rm sc}$ in $\hat{G}_{\rm sc}$, and the correponding notions of positive root and dominant weight. The Satake isomorphism gives an isomorphism
$$
\mathcal H_{K_{\rm ad}}(G_{\rm ad}(F)) \cong \mathbb C[\hat{G}_{\rm sc}/\!\!/\hat{G}_{\rm sc}].
$$
Putting this together with the Pittie-Steinberg Theorem \cite[Thm.\,2.2]{St75} on the structure of the adjoint quotient, we may state the following well-known prototype.

\begin{thm} \label{Pittie-Steinberg}
Assume $G_{\rm ad}$ is $F$-split. The Hecke algebra $\mathcal H_{K_{\rm ad}}(G_{\rm ad}(F))$ is a free polynomial algebra over $\mathbb C$. More precisely, there is an isomorphism of $\mathbb C$-algebras
$$
\mathcal H_{K_{\rm ad}}(G_{\rm ad}(F)) \cong \mathbb C[\chi_{\omega_1^\vee}, \dots, \chi_{\omega^\vee_n}],
$$
where the $\omega^\vee_i$ are the fundamental coweights for the group $G_{\rm ad}$, viewed as fundamental weights of $\hat{G}_{\rm sc}$, and $\chi_{\omega^\vee_i} = {\rm char}(V_{\omega^\vee_i})$ is the character of the corresponding irreducible representation $V_{\omega^\vee_i}$ of $\hat{G}_{\rm sc}$ having highest weight $\omega^\vee_i$.
\end{thm}

The main goal of this article is to generalize the above in two directions simultaneously. Firstly, instead of split groups we consider all quasisplit groups $G$. Secondly, instead of working with the adjoint group $G_{\rm ad}$, we only require $G$ to have a connected center. 

We will interpret the {\em spherical Hecke algebra} to mean any special maximal parahoric Hecke algebra, the setting of \cite{HaRo10}. Let $K \subset G(F)$ be any special maximal parahoric subgroup, and denote the corresponding Hecke algebra by $\mathcal H_K(G(F))$.

\subsection{Statement of Main Results}

In this subsection we assume $G$ is a quasisplit connected reductive group over $F$, with center $Z$. We assume $Z$ is connected and in addition satisfies the Hypotheses (A) and (B) from section \ref{Galois_prelim_sec}.  These hypotheses hold quite generally, for example, whenever $Z$ is an induced torus over $F$.  The first theorem is that these conditions are sufficient to guarantee the polynomial property of the Hecke algebra. We note that $K_Z = K \cap Z(F)$ is the unique maximal parahoric subgroup of the torus $Z(F)$ (see section \ref{Sat_sec}).

\begin{thmx}[Theorem \ref{main_general}] \label{Thm_A}
Under the assumptions above, $\mathcal H_K(G(F))$ is a free polynomial algebra over $\mathcal H_{K_Z}(Z(F))$, with an explicit set of monomial symmetric functions as the polynomial generators. 
\end{thmx}
We refer to Theorem \ref{main_general} for a more precise statement and description of the polynomial generators.  These generators are {\em monomial symmetric} functions $m_{\tilde{b}_1}, \dots, m_{\tilde{b}_n}$ attached to the relative Weyl-group orbits $W_F(\tilde{b}_i)$ of certain elements $\tilde{b}_i \in (X_*(T)_I)^\sigma$, see section \ref{presentations_subsec}. These do not have an immediate connection to representation theory. That connection is spelled out in the following theorem, which is the main result of this article. In order to state it, we need the notion of twisted characters, and some more notation. Let $\bar{F}$ be a fixed separable closure of $F$, let $\Gamma = {\rm Gal}(\bar{F}/F)$ and let $I \subset \Gamma$ denote the inertia subgroup.  Let $\sigma \in \Gamma$ be a fixed arithmetic Frobenius element.  The dual group $\hat{G}$ carries a smooth action of $\Gamma$, so we can form the (disconnected) complex reductive group $\hat{G}^I \rtimes \langle \sigma \rangle$.  This group has a well-defined highest weight representation $V_\lambda$ attached to any element $\lambda \in (X^*(\hat{T})_I)^{\sigma, +}$, and we can consider the twisted character $\chi^\sigma_\lambda$, an element in $\mathbb C[(X^*(\hat{T})_I)^\sigma]^{W_F}$ given by the traces of elements of the form $\hat{t} \rtimes \sigma \in \hat{T}^I \rtimes \sigma$ on $V_\lambda$,
$$
\chi^\sigma_\lambda(\hat{t}) = {\rm Char}(\hat{t} \rtimes \sigma \, | \, V_\lambda).
$$
(See section \ref{char_poly_gen_sec} for unexplained notation.) The following is the desired generalization of Theorem \ref{Pittie-Steinberg}.

\begin{thmx}[Theorem \ref{twisted_char_general}] \label{Thm_B}
Under the same assumptions as Theorem \ref{Thm_A}, there is an isomorphism of $\mathcal H_{K_Z}(Z(F))$-algebras
$$
\mathcal H_K(G(F)) \cong \mathcal H_{K_Z}(Z(F))[\chi^\sigma_{\tilde{b}_1}, \dots, \chi^\sigma_{\tilde{b}_n}].
$$
\end{thmx}

In Theorems \ref{Thm_A} and \ref{Thm_B}, the presentations are not canonical, but depend on the choice of the elements $\tilde{b}_i$ mentioned above (see section \ref{how_can_subsec}, and for a geometric interpretation of the lack of canonicity, see section \ref{geom_interpret_subsec}). 

Hypothesis (A) holds for all unramified groups, so in practice the interesting condition is Hypothesis (B). In section \ref{counter_eg}, we provide examples showing that for unramified groups, the free polynomial behavior can fail if Hypothesis (B) is not in force.  In the section \ref{unitary_sec}, we explicitly describe the spherical Hecke algebras attached to all unramified unitary groups ${\rm U}_n$ and general unitary groups ${\rm GU}_n$. We show that for each of these groups, their spherical Hecke algebras are free polynomial algebras over the spherical Hecke algebras of their centers, even though Hypothesis (B) fails to hold for groups of the form ${\rm U}_{2k}$  (see Proposition \ref{unitary_sum}).  This means that while Hypothesis (B) guarantees the polynomial behavior we seek, Hypothesis (B) for unramified groups is not equivalent to the polynomial property.  We mention finally that, among many other things it accomplishes, the forthcoming work of G\"{o}rtz-He-Rapoport \cite{GHR26+} will provide, by different methods, a complete classification of the unramified almost simple groups $G$ (so the center is often not connected!) whose spherical Hecke algebras satisfy an analogue of the polynomial property.

\medskip

Here is an outline of the remaining contents of this paper.  In section \ref{notation_sec}, we define some notation used in the article. In section \ref{Galois_prelim_sec}, we define Hypotheses (A) and (B), provide some Galois cohomological ingredients, and provide conditions under which these hypotheses hold. In section \ref{groups+roots}, we recall some known facts about the various root systems which naturally come up. In section \ref{Sat_sec}, we review the Satake Isomorphism for quasisplit groups, a special case of the results proved in \cite{HaRo10}. Section \ref{main_results_sec} is the heart of the paper, in which we construct the elements $\tilde{b}_i$ and prove Theorem \ref{Thm_A} (Theorem \ref{main_general}).  In section \ref{char_poly_gen_sec}, we deduce Theorem \ref{Thm_B} (Theorem \ref{twisted_char_general}), and in addition we discuss in this section a result which allows us to avoid twisted characters, under some connectedness assumptions; see Theorem \ref{naive_char_pres}.  In section \ref{Bern_sec}, we consider the natural generalization of question (QI) for centers of Hecke algebras with deeper level $J$.  We translate this question into a question about centers of Bernstein blocks in Lemma \ref{e_s_lem}, and then by considering principal series blocks, we show that the generalized (QI) {\em has a negative answer} in general when $J$ is strictly smaller than an Iwahori subgroup.

\subsection{AI Methodology} An LLM was used to produce the example given in section \ref{B3_eg}, based on the example produced by the authors in section \ref{A1xA1_eg}.  No other use of AI was made in the preparation of this article. The authors take full responsibility for the content of the article.

\subsection{Acknowledgements} We thank Michael Rapoport for bringing the questions addressed by this article to our attention.

\medskip

\section{Notation} \label{notation_sec}

We let $F$ denote a nonarchimedean local field, with ring of integers $\mathcal O_F$ and fixed uniformizer $\varpi \in \mathcal O_F$. Fix a separable closure $\bar{F}$ for $F$, and let $\breve{F}$ denote the completion of the maximal unramified extension $F^{\rm un}$ of $F$ in $\bar{F}$. 

Let $\sigma$ be the usual Frobenius element in ${\rm Aut}(\breve{F}/F)$; we also fix a lift of $\sigma$ in ${\rm Gal}(\bar{F}/F)$, also denoted by the symbol $\sigma$.  Let $I \subset {\rm Gal}(\bar{F}/F)$ be the inertia subgroup, which can also be identified with ${\rm Gal}(\overline{\breve F}/\breve F)$. The local Galois group $\Gamma = {\rm Gal}(\bar{F}/F)$ contains as a dense subgroup the Weil group $\mathcal W_F$, which by definition is a semidirect product $\mathcal W_F = I \rtimes \langle \sigma \rangle$.

We let $G$ denote a connected reductive group which is defined and quasisplit over $F$. Let $Z$ denote the center of $G$. We fix a Borel pair $B \supset T$ for $G$, defined over $F$.  Let $A$ denote the maximal $F$-split subtorus of $T$, so that $T = {\rm Cent}_G(T)$.

Let $W$ denote the absolute Weyl group of $(G,T)$, so that $W^\Gamma$ is the relative Weyl group over $F$. Let $(\hat{G}, \hat{B}, \hat{T})$ denote the dual Borel pair to $(G, B, T)$. There is a $\Gamma$-equivariant isomorphism  $W \cong \hat{W}$, so that $W^\Gamma \cong \hat{W}^\Gamma$.  We usually write $W_F$ instead of $W^\Gamma$ or $\hat{W}^\Gamma$.

If $H$ is any linear algebraic group, let $H^\circ$ denote its neutral connected component.

\section{Galois cohomological preliminaries} \label{Galois_prelim_sec}

Next, we establish some required cohomological arguments for quasi-split groups. Throughout this section we assume $G$ is quasisplit over $F$, and the center $Z$ of $G$ is connected.

As $Z$ is connected, we have an exact sequence of $\Gamma$-modules
\begin{equation}\label{exact sequence}
0 \rightarrow X_*(Z) \rightarrow X_*(T) \rightarrow X_*(T_{\rm ad}) \rightarrow 0.
\end{equation}
We consider the following hypotheses:
\begin{align*}
&\mbox{(A)}: ~~ X_*(Z)_I \rightarrow X_*(T)_I ~~\mbox{is injective.} \\
&\mbox{(B)}: ~~ X_*(Z)_\Gamma \rightarrow X_*(T)_\Gamma ~~\mbox{is injective.}
\end{align*}

\begin{lem}\label{Lemma 2.2}
The following are conditions under which Hypothesis \textup{(}A\textup{)} holds. 
\begin{enumerate}
    \item[(i)] Hypothesis \textup{(}A\textup{)} holds if the group $X_*(Z)_I$ is torsion-free \textup{(}which holds in particular if $G/F$ is unramified\textup{)};
    \item[(ii)] Assume $G$ is tamely ramified over $\breve F$.  Let $S \subset T$ be the maximal $\breve F$-split subtorus and let $\Phi_{\breve F} \subset X^*(S)$ denote the set of relative roots for $(G,S)$. Then Hypothesis \textup{(}A\textup{)} holds if and only if 
$$
X^*(S)/\mathbb Z[\Phi_{\breve F}]
$$
is torsion-free.
\end{enumerate}
In addition, both \textup{(A)} and \textup{(B)} hold if $Z$ is an induced torus over $F$, that is, if $\Gamma$ permutes a basis of $X_*(Z)$.
\end{lem}

\begin{proof}
For (i), note that $X_*(Z)_I \hookrightarrow X_*(Z)_I \otimes \mathbb Q \cong X_*(Z)^I \otimes \mathbb Q$ (and similarly for $T$) and $X_*(Z)^I \otimes \mathbb Q \rightarrow X_*(T)^I \otimes \mathbb Q$ is clearly injective.

For (ii), let $P \subset I$ be the wild inertia subgroup.  Then the tame inertia quotient $I/P \cong \prod_{\ell \neq p} \mathbb Z_l(1)$ has a topological generator $s \in I/P$, that is, $I/P = \overline{\langle s \rangle}$.  This group acts on $X_*(T)$ since we assumed $G$ is tamely ramified. Let $\langle s^j \rangle$ be a subgroup with $j \geq 1$ that acts trivially on $X_*(Z)$ and $X_*(T)$ . Let $\bar{s}$ be the generator of the finite cyclic group $\overline{\langle s \rangle}/\overline{\langle s^j \rangle}$.

Because $Z$ is connected, we have a short exact sequence of smooth $I$-modules
$$
0 \rightarrow X_*(Z) \rightarrow X_*(T) \rightarrow X_*(T_{\rm ad}) \rightarrow 0.
$$
Applying the snake lemma, we get an exact sequence
    $$0\rightarrow X_*(Z)^{\bar{s}}\rightarrow X_*(T)^{\bar{s}}\rightarrow X_*(T_{\mathrm{ad}})^{\bar{s}}\rightarrow X_*(Z)_{\bar{s}}\rightarrow X_*(T)_{\bar{s}}.$$
    Note that $X_*(Z)_{\bar{s}}=X_*(Z)_{I}$ and $X_*(T)_{\bar{s}}=X_*(T)_{I}$. Therefore, Hypothesis (A) holds if and only if
    $$X_*(T)^{\bar{s}}\rightarrow X_*(T_{\mathrm{ad}})^{\bar{s}}$$
    is surjective.

    We have the following two identifications:
\begin{align*}
    X_*(T)^{\bar{s}}\,=\,&X_*(T)^{I}=X_*(S)=\mathrm{Hom}(X^*(S),\mathbb{Z}) \\
    X_*(T_{\mathrm{ad}})^{\bar{s}}=X_*(T_{\mathrm{ad}})^{I}&=\mathrm{Hom}(X^*(T_{\mathrm{ad}}),\mathbb{Z})^I=\mathrm{Hom}(X^*(T_{\mathrm{ad}})_I,\mathbb{Z}).
    \end{align*}
    Note that $X^*(T_{\rm ad})_I$ is a torsion-free group and, in fact, $X^*(T_{\mathrm{ad}})_I=\mathbb Z[\Phi_{\breve{F}}]$. Also, the map $X_*(T)^{\bar{s}}\rightarrow X_*(T_{\mathrm{ad}})^{\bar{s}}$ is induced by an {\em injective} map $\mathbb Z[\Phi_{\breve F}] \hookrightarrow X^*(S)$. Hence, we see that $X_*(T)^{\bar{s}}\rightarrow X_*(T_{\mathrm{ad}})^{\bar{s}}$ is surjective if and only if $X^*(S)/\mathbb{Z}[\Phi_{\breve{F}}]$ is torsion-free. This proves (ii).

For the final assertion, note that for any torus $Z$, $X_*(Z)_\Gamma$ is torsion-free when $\Gamma$ permutes a basis of $X_*(Z)$.
\end{proof}



\smallskip

\begin{lem} \label{key_lem} Let $Z \subset G$ be the center of $G$. Assume that $Z$ is connected.
\begin{enumerate}
\item[(1)] Assume that hypothesis \textup{(}A\textup{)} holds. The sequence $(\hat{T}^I_{\rm sc})_\sigma \rightarrow (\hat{T}^I)_\sigma \rightarrow (\hat{Z}^I)_\sigma \rightarrow 1$ is exact. The map $(\hat{T}^I_{\rm sc})_\sigma \rightarrow (\hat{T}^I)_\sigma$ is injective if and only if hypothesis \textup{(}B\textup{)} holds. This is the case, for example, if $X_*(Z)_\Gamma$ is torsion-free.
\item[(2)] The sequence $1 \rightarrow (Z^I_{\hat{G}})_\sigma \rightarrow (\hat{T}^I)_\sigma \rightarrow (\hat{T}^I_{\rm ad})_\sigma \rightarrow 1$ is exact.
\item[(3)]Assume that hypothesis \textup{(}A\textup{)} holds. The sequence $(Z^I_{\hat{G}_{\rm sc}})_\sigma \rightarrow (Z^I_{\hat{G}})_\sigma \rightarrow (\hat{Z}^I)_\sigma \rightarrow 1$ is exact. The map $(Z^I_{\hat{G}_{\rm sc}})_\sigma \rightarrow (Z^I_{\hat{G}})_\sigma$ is injective under the same conditions as in \textup{(}1\textup{)}.
\end{enumerate}
\end{lem}

\begin{proof}
Under our assumption that $Z$ is connected, we have $\hat{G}_{\rm sc} = \hat{G}_{\rm der}$.  We let $\hat{T}_{\rm sc} = \hat{G}_{\rm sc} \cap \hat{T}$, a maximal torus in $\hat{G}_{\rm sc}$. Recall that $\widehat{T_{\rm ad}} = \hat{T}_{\rm sc}$.

Using (A), we obtain the short exact sequence of $\sigma$-modules
$$
0 \rightarrow X^*(\hat{Z}^I) \rightarrow X^*(\hat{T}^I) \rightarrow X^*(\hat{T}_{\rm sc}^I) \rightarrow 0.
$$
To prove (1), we need to examine when taking $\sigma$-invariants preserves the exactness. This happens if and only if 
$$
H^1(\langle \sigma \rangle, X^*(\hat{Z}^I)) \rightarrow H^1(\langle \sigma \rangle, X^*(\hat{T}^I))
$$
or equivalently,
$$
X^*(\hat{Z}^I)_\sigma \rightarrow X^*(\hat{T}^I)_\sigma, 
$$
or equivalently,
$$
X_*(Z)_\Gamma \rightarrow X_*(T)_\Gamma 
$$
is injective. This proves (1).

\smallskip

Next we claim that we have an exact sequence
\begin{equation} \label{exact2}
1 \rightarrow Z^I_{\hat{G}} \rightarrow \hat{T}^I \rightarrow \hat{T}_{\rm ad}^I \rightarrow 1.
\end{equation}
We may replace $I$ with a finite quotient $\bar{I}$ by a subgroup which acts trivially on $\hat{T}$. Then consider the exact sequence
$$
1 \rightarrow Z^{\bar{I}}_{\hat{G}} \rightarrow \hat{T}^{\bar{I}} \rightarrow \hat{T}_{\rm ad}^{\bar{I}} \rightarrow H^1(\bar{I}, Z_{\hat{G}}).
$$
Since $Z_{\hat{G}}$ has finite $|\bar{I}|$-torsion, the group $H^1(\bar{I}, Z_{\hat{G}})$ is finite. Indeed, first we take $\bar{I}$-invariants of $1 \rightarrow Z^\circ_{\hat{G}} \rightarrow Z_{\hat{G}} \rightarrow Q \rightarrow 1$ and use the finiteness of $H^1(\bar{I}, Q)$ to reduce to showing the finiteness of $H^1(\bar{I}, Z^\circ_{\hat{G}})$.  For the latter, take invariants of the exact sequence $1 \rightarrow K \rightarrow Z^\circ_{\hat{G}} \overset{|\bar{I}|}{\rightarrow} Z^\circ_{\hat{G}} \rightarrow 1$ ($K$ being the $|\bar{I}|$-torsion subgroup), and use that $|\bar{I}|: H^1(\bar{I}, Z^\circ_{\hat{G}}) \rightarrow H^1(\bar{I}, Z^\circ_{\hat{G}})$ is trivial. So we have surjectivity on connected components
$$
(\hat{T}^{\bar{I}})^\circ \twoheadrightarrow (\hat{T}_{\rm ad}^{\bar{I}})^\circ.
$$
On the other hand, $\hat{T}_{\rm ad}^{\bar{I}}$ is connected by \cite[A.1(i)]{HR20}. Writing in terms of the original $I$, we have an exact sequence
$$
1 \rightarrow Z^I_{\hat{G}} \rightarrow \hat{T}^I \rightarrow \hat{T}_{\rm ad}^I \rightarrow 1,
$$
as desired. Now we claim that the $\sigma$-coinvariants of this remains exact.  We need to prove that $X^*(\hat{T}^I)^\sigma \rightarrow X^*(Z_{\hat{G}}^I)^\sigma$ is surjective. This holds if and only if 
$$
H^1(\langle \sigma \rangle, X^*(\hat{T}_{\rm ad}^I)) \rightarrow H^1(\langle \sigma \rangle, X^*(\hat{T}^I))
$$
is injective. This holds if and only if
$$
X_*(T_{\rm sc})_\Gamma = (X_*(T_{\rm sc})_{I})_\sigma \rightarrow (X_*(T)_I)_\sigma = X_*(T)_\Gamma
$$
is injective. But the left hand side is torsion-free ($\Gamma$ permutes the basis of simple coroots, as $G/F$ is quasisplit) so this last injectivity holds. This proves (2).

Finally, consider the commutative diagram
$$
\xymatrix{
(\hat{T}^I_{\rm sc})_\sigma \ar[r]&  (\hat{T}^I)_\sigma \\
(Z_{\hat{G}_{\rm sc}}^I)_\sigma \ar[r] \ar[u]  & (Z^I_{\hat{G}})_\sigma ~~ . \ar[u]  
}
$$
The top horizontal arrow in injective if and only if we make the extra assumption in (1).  The vertical arrows are always injective by (2), and their cokernels are isomorphic.  Therefore the bottom horizontal arrow is injective precisely when the top horizontal arrow is injective. This proves (3).
\end{proof}

\section{Groups and root systems} \label{groups+roots}

\subsection{Summary of some known results}

Let $G$ be a quasi-split group over a nonarchimedean local field $F$, with fixed Borel pair $B \supset T$ defined over $F$. Let $\Phi = \Phi(G,B,T) \subset X^*(T)$ be the set of absolute roots. Let $\Phi_F \subset X^*(T)^\Gamma \otimes \mathbb Q$ denote the (not necessarily reduced) set of relative roots for $(G,B,T)$ over $F$. Let $\breve{\Sigma} \subset X^*(T)^I \otimes \mathbb Q$ denote the set of \'{e}chelonnage roots, with dual system $\breve{\Sigma}^\vee$ (see \cite[$\S4.3$]{Hai18}). Let $\Sigma_0 \subset X^*(T)^\Gamma \otimes \mathbb Q$ denote the set of \'{e}chelonnage roots for $(G,B,T)$ over $F$ (see \cite[$\S6.2$]{Hai18}). Let $\widetilde{\Sigma}_0$ denote the set of Knop roots for $(G, B, T)$ over $F$  (see \cite[$\S6.3$]{Hai18}). What follows is a summary of some known facts about these objects.

\begin{enumerate}
\item[(I)] The group $\hat{G}^{I,\circ} : = (\hat{G}^I)^\circ$ is a connected reductive group (which we take over $\mathbb C$) with Borel pair $\hat{B}^{I,\circ} \supset \hat{T}^{I,\circ}$, and there is a simple-basis-preserving bijection 
$$
\Phi(\hat{G}^{I,\circ}, \hat{B}^{I,\circ}, \hat{T}^{I,\circ}) \cong \breve{\Sigma}^\vee.
$$
See \cite[Prop.\,4.1]{Hai15} and \cite[Cor.\,5.3]{Hai18}.
\item[(II)] We can view $\widehat{\hat{G}^{I,\circ}}$ as a split connected reductive group over $\breve{F}$. The action of $\sigma$ on $\breve{\Sigma}$ induces a descent datum on the $\breve F$-group $\widehat{\hat{G}^{I,\circ}}$ and allows us to view the latter as a quasisplit connected reductive $F$-group.  Its absolute root system can be identified with $\breve{\Sigma}$.  The set of restrictions ${\rm res}_\sigma \alpha$ for $\alpha$ a simple positive root in $\breve{\Sigma}$ can be identified with the simple positive roots in the Knop root system $\tilde{\Sigma}_0 = {\rm res}_\sigma(\breve \Sigma)$. See \cite[Thm.\,6.8]{Hai18}.  
\item[(III)] Because we are sometimes defining $\widehat{\hat{G}^{I,\circ}}$ over $F$ (which might have characteristic 2), the root system of the $\sigma$-fixed point subgroup is one of two possibilities:
\begin{enumerate}
    \item[(a)] If ${\rm char}(F) \neq 2$, then the root system of the $F$-group $(\widehat{\hat{G}^{I,\circ}})^\sigma$ is identified with $\widetilde{\Sigma}_0 = {\rm res}_\sigma(\breve{\Sigma})$; 
    \item[(b)] If ${\rm char}(F) =2$, then the root system of the $F$-group $(\widehat{\hat{G}^{I,\circ}})^\sigma$ is identified with ${\Sigma}_0$. 
\end{enumerate}
See \cite[item(ii) in the proof of Prop.\,4.1]{Hai15} and \cite[Thms.\,6.3 and 6.8]{Hai18}.
\item[(IV)] The group $\hat{G}_{\rm sc}^I := (\hat{G}_{\rm sc})^I$ is a product of simply connected and adjoint groups (see \cite[Prop.\,A.1]{HR20}) and, in particular, $\hat{G}_{\rm sc}^I$ and $\hat{T}^I_{\rm sc}$ are connected (see (VI) below). Similar comments then apply to $(\widehat{\hat{G}^I_{\rm sc}})^\sigma$ and $(\widehat{\hat{T}^I_{\rm sc}})^\sigma$, which implies that $X_*(\hat{T}_{\rm sc}^I)_\sigma = X^*(\widehat{\hat{T}^I_{\rm sc}})_\sigma$ is torsion-free. 

\item[(V)] If $G$ is unramified over $F$, then $\widehat{\hat{G}^{I,\circ}} = G$ and $\Phi = \breve{\Sigma}$ and $\widetilde{\Sigma}_0 = (\Phi_F)_{\rm red}$, the system of short roots in the relative roots $\Phi_F$. See \cite[Thm.\,6.8]{Hai18}.
\item[(VI)] Note that in general $\pi_0(\hat{T}^I) \cong \pi_0(\hat{G}^I)$ (see \cite[Prop.\,4.1(d)]{Hai15}) and that $\hat{G}^I$ is connected whenever $Z_{\hat{G}}^I$ is connected (see \cite[Lem.\,4.6(ii)]{Hai15}). 

\item[(VII)]  Let $H = \hat{G}^{I,\circ}$, a connected reductive group over $\mathbb C$, with maximal torus $T_H := \hat{T}^{I, \circ}$.  Then $\widehat{\hat{H}^{\sigma, \circ}}$ is a connected reductive group (over $\mathbb C$ again) with maximal torus $\widehat{\widehat{T_H}^{\sigma, \circ}}$ and with root system isomorphic to $\widetilde{\Sigma}_0^\vee$ (see \cite[Thm.\,7.7 \and {\bf ff.}]{Hai18}). We have $X^*(T_H)^\sigma = X_*(\widehat{T_H})^\sigma = X_*(\hat{S}_{H,\sigma})$ where $\hat{S}_{H,\sigma}$ denotes the maximal $\sigma$-split subtorus of $\widehat{T_H}$.  As $\hat{S}_{H, \sigma} \subseteq \widehat{T_H}^{\sigma, \circ} \subseteq \hat{S}_{H, \sigma}$, it follows that $X_*(\hat{S}_{H, \sigma}) = X_*(\widehat{T_H}^{\sigma, \circ})$, and so $X^*(T_H)^\sigma = X^*(\widehat{\widehat{T_H}^{\sigma, \circ}})$.
\end{enumerate}

\subsection{A Criterion for Hypothesis (B) when $\widehat{T}^I$ is connected}

Assuming Hypothesis (A) holds and that $\widehat{T}^I$ is connected, we will state an equivalent condition for Hypothesis (B) to hold. 

Starting from Hypothesis (A), we get the short exact sequence
$$
0 \rightarrow X_*(Z)_I \rightarrow X_*(T)_I \rightarrow X_*(T_{\rm ad})_I \rightarrow 0.
$$
Taking $\sigma$-fixed points, we obtain the exact sequence
$$
0 \rightarrow (X_*(Z)_I)^\sigma \rightarrow (X_*(T)_I)^\sigma \rightarrow {\rm Hom}(X_*(\hat{T}_{\rm sc}^I), \mathbb Z)^\sigma \rightarrow X_*(Z)_\Gamma \rightarrow X_*(T)_\Gamma.
$$
Here we used the fact that $\hat{T}^I_{\rm sc}$ is connected, which is not an assumption (see (IV)). Therefore, Hypothesis (B) holds if and only if 
$$
(X_*(T)_I)^\sigma \rightarrow {\rm Hom}(X_*(\hat{T}^I_{\rm sc}), \mathbb Z)^\sigma
$$
is surjective. Now we recall our assumption that $\hat{T}^I$ is connected, so that $\widehat{\hat{T}^I}$ exists as a maximal $F$-rational torus in $\widehat{\hat{G}^I}$. We see that Hypothesis (B) holds if and only if the following map 
$$
X_*(\widehat{\hat{T}^I})^\sigma \rightarrow {\rm Hom}(X_*(\hat{T}_{\rm sc}^I), \mathbb Z)^\sigma
$$
is surjective.
Now, let $A' \subset \widehat{\hat{T}^I}$ be the maximal $\sigma$-split subtorus. Hence $X_*(\widehat{\hat{T}^I})^\sigma = X_*(A')$. 

The group $X^*(\widehat{\hat{T}^I_{\rm sc}})_\sigma$ is a sublattice of $X^*(A') \otimes \mathbb Q$. Indeed, it is sufficient to note, using the proof of (IV), that $X^*(\widehat{\hat{T}^I_{\rm sc}})_\sigma = X^*((\widehat{\hat{T}^I_{\rm sc}})^\sigma)$ is freely generated over $\mathbb Z$ by various fundamental weights (resp.,\,simple roots) coming from the simply-connected (resp.,\,adjoint) simple factors of $(\widehat{\hat{G}^I_{\rm sc}})^\sigma$. Each of those simple roots and fundamental weights is contained in $X^*(A') \otimes \mathbb Q$, by (III). Further, this means that the natural map considered above,
\begin{equation}\label{natural_map}
{\rm Hom}(X^*(A'), \mathbb Z) \rightarrow {\rm Hom}(X^*(\widehat{\hat{T}^I_{\rm sc}})_\sigma, \mathbb Z),
\end{equation}
comes from a homomorphism $X^*(\widehat{\hat{T}^I_{\rm sc}})_\sigma \rightarrow X^*(A')$, which is {\em injective}.  

Now we see that Hypothesis (B) holds if and only if (\ref{natural_map}) is surjective.  This happens if and only if
$$
X^*(A')/X^*(\widehat{\hat{T}^I_{\rm sc}})_\sigma
$$
is torsion-free.

We have proved:

\begin{prop}
Suppose that the $F$-group $G$ with connected center is quasisplit, satisfies Hypothesis \textup{(}A\textup{)}, and is such that $\hat{G}^I$ is connected.  Then in the notation above, Hypothesis \textup{(}B\textup{)} holds if and only if $X^*(A')/X^*(\widehat{\hat{T}^I_{\rm sc}})_\sigma$ is torsion-free.
\end{prop}

Assume $G$ is unramified over $F$, so that $(\widehat{\hat{G}^I}) = G$ and $A' = A$, the $F$-split component of $T$. Of course $\hat{T}^I = \hat{T}$ is automatically connected. Using (V), we also see that $X^*(\widehat{\hat{T}^I_{\rm sc}})_\sigma = X^*(T_{\rm ad})_\sigma$ is identified with the lattice spanned by the short restrictions to $A$ of the absolute roots, that is, $X^*(\widehat{\hat{T}^I_{\rm sc}})_\sigma = \mathbb Z[\Phi_F]$.  

\begin{cor}\label{equivalent (B)} If $G$ is unramified, then Hypothesis \textup{(}B\textup{)} holds if and only if
$$
X^*(A)/\mathbb Z[\Phi_F]
$$
is torsion-free.
\end{cor}

\section{The Satake isomorphism for quasisplit groups}\label{Sat_sec}

We shall use the set-up of \cite{HaRo10}, eventually considering only the quasisplit setting. Let $K$ be a special maximal parahoric subgroup of $G(F)$, corresponding to a special vertex in the Bruhat-Tits building of $G(F)$.  
Let $\mathcal H_K(G(F)) = C^\infty_c(K\backslash G(F)/K, \mathbb C)$ be the associative algebra of $\mathbb C$-valued $K$-bi-invariant compactly supported functions on $G(F)$. The multiplication is defined using convolution $f_1 * f_2$ of $f_1, f_2 \in \mathcal H_K(G(F))$, where
$$
(f_1 * f_2)(g) = \int_{G(F)} f_1(x)\,f_2(x^{-1}g)\,dx
$$
is defined using the Haar measure $dx$ on $G(F)$ such that ${\rm vol}_{dx}(K)=1$.

Now suppose $G$ is quasisplit over $F$. Let $A \subset G$ be a maximal $F$-split torus, and let $T = C_G(A)$, a maximal torus defined over $F$.  We may assume that the apartment in the Bruhat-Tits building which is associated to $A$ contains the special vertex corresponding to $K$.  Let $W_F = W(G,A)$ denote the relative Weyl group for $G/F$; by definition $W(G,A) = N_G(A)/C_G(A) = N_G(A)/T$. Let $W = N_G(T)/T$ denote the absolute Weyl group.  It carries an action of $\Gamma$, and we have a well-known identification $W_F = W^\Gamma$. The following result is the Satake isomorphism in this context.

\begin{thm}
    There is an isomorphism of $\mathbb C$-algebras
    $$
    \mathcal H_K(G(F)) ~ \cong ~  \mathbb C[(X_*(T)_I)^\sigma]^{W_F} = \mathbb C[(\hat{T}^I)_\sigma/W_F],
    $$
    the $\mathbb C$-algebra of regular functions on the affine variety $(\hat{T}^I)_\sigma/W_F$.
\end{thm}

\begin{proof}
This is proved in \cite[Thm.\,1.0.1 \and Prop.\,11.1.2]{HaRo10}.
\end{proof}

Now we also assume $Z$ is connected. There is a unique parahoric subgroup $Z(\breve F)_1 \subset Z(\breve F)$.  Taking $\sigma$-invariants, we get the unique parahoric subgroup of $Z(F)$, namely,
$$
Z(F)_1 = (Z(\breve F)_1)^\sigma.
$$
Similarly we have $T(F)_1 = (T(\breve F)_1)^\sigma$. This follows from the definition of these objects as the kernels of the Kottwitz homomorphisms when defined on $T(\breve F)$ and on $T(F)$, see \cite[$\S7$]{Ko97}.

The Hypothesis (A) that $X_*(Z)_I \hookrightarrow X_*(T)_I$ is injective is equivalent, via the Kottwitz homomorphism (see \cite[$\S7$]{Ko97}), to the injectivity of
$$
Z(\breve F)/Z(\breve F)_1 \hookrightarrow T(\breve F)/T(\breve F)_1.
$$
Taking $\sigma$-invariants and using the triviality $H^1(\langle \sigma \rangle, T(\breve F)_1) = \{ 1\}$ (similarly for $Z$) proved in \cite[$\S7$]{Ko97}, we obtain the injective map
$$
Z(F)/Z(F)_1 \hookrightarrow T(F)/T(F)_1.
$$
It is known that $T(F)_1 = K \cap T(F)$ (see \cite[Lem.\,4.2.1]{HaRo10}). The inclusion above yields $Z(F)_1 = Z(F) \cap T(F)_1$. We therefore conclude that
\begin{equation} \label{Z_par}
Z(F)_1 = Z(F) \cap K.
\end{equation}
Henceforth, we write $K_Z := Z(F)_1$. Under our Hypothesis (A), there is an embedding $\mathcal H_{K_Z}(Z(F)) \hookrightarrow \mathcal H_K(G(F))$.  Indeed, Hypothesis (A) gives rise to an embedding
$$
(X_*(Z)_I)^\sigma \hookrightarrow (X_*(T)_I)^\sigma.
$$
Then $\mathcal H_{K_Z}(Z(F)) \hookrightarrow \mathcal H_K(G(F))$ is defined via the Satake isomorphisms, that is, so that the following diagram commutes: 
$$
\xymatrix{
\mathcal H_{K_Z}(Z(F)) \ar[r] \ar[d]_{\wr} & \mathcal H_K(G(F)) \ar[d]_{\wr} \\
\mathbb C[(X_*(Z)_I)^\sigma] \ar@{^(_->}[r] & \mathbb C[(X_*(T)_I)^\sigma]^{W_F}.
}
$$

\section{Main results in the general case} \label{main_results_sec}

\subsection{Presentations} \label{presentations_subsec}

In this section, we assume that $G/F$ is quasisplit, $Z$ is connected, and that both hypotheses (A) and (B) hold. Henceforth, we write $\mathcal H_K(G)$ for $\mathcal H_K(G(F))$.

By Lemma \ref{key_lem}, we have an exact sequence
\begin{equation}\label{2.3_ex_seq}
0 \rightarrow (X_*(Z)_I)^\sigma \rightarrow (X_*(T)_I)^\sigma \rightarrow (X_*(T_{\rm ad})_I)^\sigma  \rightarrow 0.
\end{equation}

In case $\hat{G}_{\rm sc}^I$ is simply connected (see (IV)), let $\breve \omega^\vee_\alpha \in X_*(T_{\rm ad})_I$ be the fundamental coweight corresponding to a simple root $\alpha \in \breve \Sigma$. The group $\langle \sigma \rangle$ acts on the set $\breve \Delta$ of simple roots in $\breve \Sigma$, so it also acts on the corresponding set of coweights $\breve \omega^\vee_\alpha$ in case $\hat{G}_{\rm sc}^I$ is simply connected.

The group $\hat{G}_{\rm sc}^I$ is a connected reductive group that has maximal torus $\hat{T}_{\rm sc}^I$ (see (IV)). Thus $\hat{G}_{\rm sc}^I$ is a product of (almost) simple factors 
$$
\hat{G}_{\rm sc}^I = \prod_{i=1}^l H_i
$$
corresponding to the decomposition into simple root subsystems
$$
\breve \Sigma^\vee = \breve{\Sigma}^\vee_1 \cup \cdots \cup \breve \Sigma^\vee_l. 
$$
(See (I); the groups $\hat{G}$ and $\hat{G}_{\rm sc}$ have the same roots, and the procedure to describe the roots of the $I$-fixed points in each case is the same, so the roots of $\hat{G}_{\rm sc}^I$ are the same as the roots of $\hat{G}^I$.)

Further, $H_i$ is either simply connected, or adjoint and {\em not} simply connected; in the latter case, it is isomorphic to some ${\rm SO}_{2n+1}$ (see (IV), and \cite[App.\,A.1]{HR20}). We have a corresponding decomposition  
$$
X_*(T_{\rm ad})_I = \oplus_i \Lambda_i,
$$
where the lattices $\Lambda_i$ are spanned by basis vectors corresponding to each factor, which are determined as follows. The lattice $X_*(T_{\rm ad})_I = X^*(\hat{T}_{\rm sc}^I)$ acquires a basis by taking the basis of fundamental ${\breve \Sigma}^\vee_i$-weights $\omega^\vee_\alpha$ for the $i$-th factor $\breve \Sigma_i$, if $H_i$ is simply connected, and by taking a basis consisting of dominant elements in the root lattice for $\breve \Sigma^\vee_i$, if $H_i$ is adjoint and {\em not} simply connected. In the latter case, $H_i \cong {\rm SO}_{2n+1}$ and in Boubaki's notation we may take  $\omega^\vee_1, \dots, \omega^\vee_{n-1}, 2\omega^\vee_n$ for such a basis, where the $\omega^\vee_j$ are the fundamental weights for the root system $\breve \Sigma^\vee_i$, of type $B_n$. In the general case, let us denote the resulting set of basis elements by $\{\breve b_\alpha\}_{\alpha \in \breve \Delta}$. 

The group $\langle \sigma \rangle$ acts on the set $\breve \Delta$ of simple roots in $\breve \Sigma$, so it acts on the corresponding set of basis elements $\breve b_\alpha$.  Let us denote an orbit in $\breve \Delta$ by the symbol $O$, and denote the set of all orbits by $\{O\}$.

\begin{lem} We have the following statements concerning the basis:
\begin{enumerate}
\item[(a)] The lattice $(X_*(T_{\rm ad})_I)^\sigma$ has a $\mathbb Z$-basis given by the elements
$$
b_{O} := \sum_{\alpha \in O} \breve b_\alpha,
$$
where $O \in \{O\}$.
\item[(b)] If $\hat{G}_{\rm sc}^I$ is simple and simply connected, then this basis coincides with the set of fundamental coweights in $(X_*(T_{\rm ad})_I)^\sigma$ which is dual to the simple roots in the Knop root system $\widetilde{\Sigma}_0$.
\item[(c)] If $\hat{G}_{\rm sc}^I$ is simple, adjoint, and {\em not} simply connected \textup{(}hence isomorphic to ${\rm SO}_{2n+1}$\textup{)}, then the basis elements are described in terms of the fundamental weights $\omega^\vee_j$ in the type $B_n$ root system $\widetilde{\Sigma}_0^\vee$ as $\omega^\vee_1,\dots \omega^\vee_{n-1}, 2\omega^\vee_n$. 
\end{enumerate}
\end{lem}

\begin{proof}
Parts (a) and (b) are clear from the discussion above, taking into account item (II). Part (c) follows likewise, using the fact that for a simple root system of type $B_n$, the only automorphism $\sigma$ of the Dynkin diagram is $\sigma = {\rm id}$.
\end{proof}


For convenience, we will now number the objects $b_{O}$, and write them simply as $b_1, \dots, b_n$, where $n = \#\{O\}$. Using (\ref{2.3_ex_seq}), we may choose lifts
$$
 (X_*(T)_I)^\sigma \ni \tilde{b}_i ~ \mapsto ~ b_i \in (X_*(T_{\rm ad})_I)^\sigma.
$$

\begin{rmk} \label{section_rmk}
Let 
$$
\mathfrak{s}: (X_*(T_{\rm ad})_I)^\sigma \rightarrow (X_*(T)_I)^\sigma 
$$
be any section of the map $(X_*(T)_I)^\sigma \rightarrow (X_*(T_{\rm ad})_I)^\sigma$ with the property that, restricted to the set $\{b_{O}\}_O$, it is the map $b_i \mapsto \tilde{b}_i$.

Recall that $W_F = W^\Gamma$ is the relative Weyl group for $G/F$, and also the Weyl group corresponding to the systems of roots $\widetilde{\Sigma}_0$ and $\Sigma_0$. 
Note that $W_F$ acts trivially on the summand $(X_*(Z)_I)^\sigma$ in $(X_*(T)_I)^\sigma$. The section $\mathfrak{s}$ is not necessarily $W_F$-invariant, but we have
$$
w(\mathfrak{s}(\lambda)) - \mathfrak{s}(w(\lambda)) =: z_{w, \lambda} \in (X_*(Z)_I)^\sigma
$$
for each $\lambda \in (X_*(T_{\rm ad})_I)^\sigma$.  The choice of section $\mathfrak{s}$ gives rise to a splitting, that is, to an isomorphism of abelian groups
$$
(X_*(T)_I)^\sigma \cong (X_*(Z)_I)^\sigma \oplus (X_*(T_{\rm ad})_I)^\sigma
$$
and therefore to an algebra isomorphism 
\begin{equation*}
\mathbb C[(X_*(T)_I)^\sigma] \cong \mathbb C[(X_*(Z)_I)^\sigma]\, \otimes \, \mathbb C[(X_*(T_{\rm ad})_I)^\sigma].
\end{equation*}
By the Satake isomorphism, $\mathcal H_K(G) \cong C[(X_*(T)_I)^\sigma]^{W_F}$. Because $\mathfrak s$ might not be $W_F$-equivariant, we cannot immediately assert that the above isomorphism yields an isomorphism
$$
\mathbb C[(X_*(T)_I)^\sigma]^{W_F} \cong \mathbb C[(X_*(Z)_I)^\sigma]\, \otimes \, \mathbb C[(X_*(T_{\rm ad})_I)^\sigma]^{W_F},
$$
meaning that we cannot immediately reduce the proof of Theorem \ref{main_general} below to the case $G = G_{\rm ad}$. It is not clear to us exactly when the splitting of (\ref{2.3_ex_seq}) can be arranged to be $W_F$-equivariant, but luckily this will not matter for our argument. (It seems that it is usually not possible: for $G = {\rm GL}_n$ with $n \geq 2$, there is no Weyl-equivariant lift.)

For $\lambda \in (X_*(T)_I)^\sigma$, we write $e^\lambda$ when this is viewed as an element in the group ring $\mathbb C[(X_*(T)_I)^\sigma]$. The notation will also apply to $(X_*(T_{\rm ad})_I)^\sigma$. Therefore, setting $a_{w,\lambda} := e^{z_{w,\lambda}}$ for $\lambda \in (X_*(T_{\rm ad})_I)^\sigma$, which is a unit in $\mathbb C[X_*(Z)_I)^\sigma]$, we have 
$$
e^{w(\mathfrak{s}(\lambda))} = a_{w,\lambda}\,e^{\mathfrak{s}(w(\lambda))}.
$$
We can rewrite this identity as follows, letting $a \in \mathbb C[(X_*(Z)_I)^\sigma]$,
\begin{align} \label{unit}
w(a \otimes e^{\mathfrak{s}(\lambda)}) &= a\, a_{w,\lambda} \otimes e^{\mathfrak{s}(w(\lambda))} \\
\mbox{for a unique}\,\,&a_{w, \lambda} \in \mathbb C[X_*(Z)_I)^\sigma]^\times. \notag
\end{align}
In fact, as $w$ has order dividing $|W_F|$, it follows that 
$$
a_{w,\lambda} \, a_{w, w(\lambda)} \,\cdots \, a_{w, w^{|W_F|-1}(\lambda)} = 1.
$$
One can show that $w(\mathfrak{s}(\lambda)) = \mathfrak{s}(\lambda)$ if and only if $w(\lambda) = \lambda$. 
\end{rmk}

\medskip

\begin{dfn}\label{m_i_def}
Given $\tilde{b}_i$, let 
$$
\tilde{m}_i := \tilde{m}(\tilde{b}_i) : = \sum_{\lambda \in W_F(\tilde{b}_i)} e^\lambda.
$$
\end{dfn}



\begin{thm} \label{main_general}
In the above situation, each choice of lifts $\tilde{b}_i$ of the given basis elements $b_i$ gives rise to a presentation
$$
\mathcal H_K(G) \cong \mathcal H_{K_Z}(Z)[X_1, \dots, X_n]
$$
where $X_i$ is sent to $\tilde{m}_i \in \mathbb C[(X_*(T)_I)^\sigma]^{W_F} \cong \mathcal H_K(G)$.    
\end{thm}

\begin{proof}
Throughout, we fix a section $\mathfrak{s}$ as in Remark \ref{section_rmk}, and use the resulting decomposition of $\mathbb C[(X_*(T)_I)^\sigma]$.

First, we prove that the elements $\tilde{m}_1, \dots, \tilde{m}_n$ are algebraically independent over $\mathcal H_{K_Z}(Z)$. Suppose that we have a polynomial $f(X_1, \dots, X_n) \in \mathcal H_{K_Z}(Z)[X_1,\dots, X_n]$ such that 
$$
f(\tilde{m}_1,\dots, \tilde{m}_n) = 0.
$$
Among all monomials appearing in $f$ with a nonzero coefficient, choose one, call it $X_1^{a_1}\cdots X_n^{a_n}$, such that 
$$
a_1 \tilde{b}_1 + \cdots + a_n \tilde{b}_n
$$
is a maximal element in the partially ordered set of dominant coweights in $(X_*(T)_I)^{\sigma, +}$ which appear in $f(\tilde{m}_1, \dots, \tilde{m}_n)$ when it is expanded as an element in $\mathbb C[(X_*(T)_I)^\sigma]$. Here, {\em maximal} is relative to the usual partial order defined with respect to the set of positive coroots $\widetilde{\Sigma}_0^{\vee,+}$. Suppose that the coefficient with which it appears is $c_{\underline{a}_\bullet} \in \mathcal H_{K_Z}(Z)$. The term 
$$
c_{\underline{a}_\bullet}\,e^{a_1\tilde{b}_1}\cdots e^{a_n \tilde{b}_n}
$$
appears in $f(\tilde{m}_1, \dots, \tilde{m}_n)$, but due to the maximality of the underlying coweight, it cannot be canceled by any other term appearing in $f(\tilde{m}_1, \dots, \tilde{m}_n)$.  Here we use the fact that $\tilde{b}_1, \dots, \tilde{b}_n$ are linearly independent over $\mathbb Z$, by construction. This forces $c_{\underline{a}_\bullet} = 0$, a contradiction. This proves the desired independence of the elements $\tilde{m}_1, \dots, \tilde{m}_n$.

Next, we claim that the elements $\tilde{m}_1, \dots, \tilde{m}_n$ generate $\mathcal H_K(G) = \mathbb C[(X_*(T)_I)^\sigma]^{W_F}$ as an algebra over $\mathcal H_{K_Z}(Z) = \mathbb C[(X_*(Z)_I)^\sigma]$. Let $h \in \mathbb C[(X_*(T)_I)^\sigma]^{W_F}$. If $e^\nu$ for $\nu \in (X_*(T)_I)^\sigma$ appears in the support of $h$, the $W_F$-invariance means that $e^{\nu_d}$ also appears, where $\nu_d$ is the dominant element in $W_F(\nu)$. In the support of $h$, choose an element of the form $e^{\mu}$ where $\mu$ is dominant and is a maximal element among all elements in the support of $h$. By $W_F$-invariance, the term
$$
\sum_{\nu \in W_F(\mu)} e^\nu
$$
appears in the support of $h$, with the same coefficient as that of $e^\mu$; let us say this coefficient is $c_\mu \in \mathcal H_{K_Z}(Z)$. Write 
$$
\mu = a + a_1 \tilde{b}_1 + \cdots + a_n \tilde{b}_n.
$$
for some integers $a_i \geq 0$ and some $a \in (X_*(Z)_I)^\sigma$. We can do this because our choice of elements $b_1, \dots b_n$ represents all of the $W_F$-orbits of a set of generators of $(X_*(T_{\rm ad})_I)^{\sigma, +}$. Then the difference
\begin{equation}\label{h-?}
h - c_\mu\,e^a\big((\tilde{m}_1)^{a_1}\cdots (\tilde{m}_n)^{a_n}\big)
\end{equation}
is $W_F$-invariant and no longer involves the $W_F$-symmetrization of $e^\mu$.  We have potentially added new terms that did not appear in $h$, but the terms we have added are $W_F$-symmetrizations of elements strictly within the convex hull of the set $W_F(\mu)$.  Therefore, if we repeat the above procedure with (\ref{h-?}) instead of $h$, we will continue to shrink the support. We conclude that $h \in \mathcal H_{K_Z}(Z)[\tilde{m}_1, \dots, \tilde{m}_n]$.
\end{proof}

\subsection{How canonical is the presentation?}\label{how_can_subsec}

Consider the case $G = G_{\rm ad}$, and let $K_{\rm ad} \subset G_{\rm ad}(F)$ denote the special maximal parahoric subgroup corresponding to $K \subset G(F)$.  By Theorem \ref{main_general}, $\mathcal H_{K_{\rm ad}}(G_{\rm ad})$ is a polynomial algebra in $n$ variables over $\mathbb C$, and hence there is an abstract isomorphism of $\mathcal H_{K_Z}(Z)$-algebras
\begin{equation} \label{tensor_splitting_eq}
\mathcal H_K(G) \cong \mathcal H_{K_Z}(Z) \otimes_{\mathbb C} \mathcal H_{K_{\rm ad}}(G_{\rm ad}).
\end{equation}

In fact we have the following more precise statement. Let $m_i = m_i(b_i)$ be defined as in Definition \ref{m_i_def}.

\begin{prop}
Each choice of generators $b_1, \dots, b_n$ as above gives rise to a presentation
$$
\mathbb C[X_1, \dots, X_n] \overset{\sim}{\rightarrow} \mathbb C[(X_*(T_{\rm ad})_I)^\sigma]^{W_F} \cong \mathcal H_{K_{\rm ad}}(G_{\rm ad}),
$$
given by $X_i \mapsto m_i$. Each choice of lifts $\tilde{b}_i \mapsto b_i$ as above determines a presentation
$$
\mathcal{H}_{K_Z}(Z)[X_1, \dots, X_n] \overset{\sim}{\rightarrow} \mathbb C[(X_*(T)_I)^\sigma]^{W_F} \cong \mathcal H_K(G)
$$
given by $X_i \mapsto \tilde{m}_i$, which lifts the previous presentation. Moreover, different choices of the data $\{(b_i, \tilde{b}_i)\}$  yield distinct presentations.
\end{prop}

\begin{proof}
The proof is straightforward. The final statement follows from the observation that the $W_F$-symmetrizations of the $b_i$ (resp.,\,the $\tilde{b}_i)$ are pairwise distinct, since the $b_i$ are all pairwise distinct dominant elements.
\end{proof}

\subsection{Geometric Interpretation} \label{geom_interpret_subsec}

Recall that $W$ denotes the absolute Weyl group, and that $W^\Gamma$ is the relative Weyl group $W_F$ over $F$. Let $(\hat{G}, \hat{B}, \hat{T})$ denote the dual Borel pair to $(G, B, T)$. There is a $\Gamma$-equivariant isomorphism  $W \cong \hat{W}$, so that $\hat{W}^\Gamma \cong {W}^\Gamma$.

We have $\hat{G}_{\rm der} = \hat{G}_{\rm sc}$ since $Z$ is connected. There is a presentation $\hat{G} = \hat{G}_{\rm sc} \times^{Z_{\hat{G}_{\rm sc}}} Z_{\hat{G}}$, and hence a presentation $\hat{T} = \hat{T}_{\rm sc} \times^{Z_{\hat{G}_{\rm sc}}} Z_{\hat{G}}$. We also have 
$$
(\hat{T}^I)_\sigma = (\hat{T}^I_{\rm sc})_\sigma \times^{(Z_{\hat{G}_{\rm sc}}^I)_\sigma} (Z^I_{\hat{G}})_\sigma,
$$
by Lemma \ref{key_lem}(1,3). Indeed, those results show that the sequence 
$$
1 \rightarrow (Z^I_{\hat{G}_{\rm sc}})_\sigma \rightarrow (\hat{T}^I_{\rm sc})_\sigma \times (Z_{\hat{G}}^I)_\sigma \rightarrow (\hat{T}^I)_\sigma \rightarrow 1
$$
is exact. 

The group $\hat{W}^\Gamma$ acts on both sides, and we deduce an isomorphism of affine algebraic varieties over $\mathbb C$
$$
(\hat{T}^I)_\sigma/W_F = (\hat{T}^I_{{\rm sc}})_\sigma/W_F\times^{(Z_{\hat{G}_{\rm sc}}^I)_\sigma} (Z^I_{\hat{G}})_\sigma.
$$
By Lemma \ref{key_lem}(3), we have $(Z^I_{\hat{G}})_\sigma/(Z^I_{\hat{G}_{\rm sc}})_\sigma \cong (\hat{Z}^I)_\sigma$.  Hence projection to the second factor gives a surjective morphism of varieties of the above variety to $(\hat{Z}^I)_\sigma$.

\begin{prop} \label{non-can_spl_lem}
We assume as usual that $G$ has connected center $Z$ and satisfies Hypotheses \textup{(}A\textup{)} and $\textup{(}B\textup{)}$. There is a non-canonically trivial fibration 
$$
(\hat{T}^I)_\sigma/W_F \rightarrow (\hat{Z}^I)_\sigma
$$
with fiber $(\hat{T}^I_{{\rm sc}})_\sigma/W_F$. Furthermore, isomorphisms of $\mathcal H_{K_Z}(Z)$-algebras as in \textup{(}\ref{tensor_splitting_eq}\textup{)} correspond bijectively to isomorphisms of $(\hat{Z}^I)_\sigma$-fibrations 
$$
(\hat{T}^I)_\sigma/W_F \cong (\hat{Z}^I)_\sigma \, \times  \, (\hat{T}_{\rm sc}^I)_\sigma/W_F.
$$
\end{prop}

\begin{proof}
It is only necessary to know that (non-canonical) isomorphisms as in \textup{(}\ref{tensor_splitting_eq}\textup{)} exist. But this is what is provided by Theorem \ref{main_general}.
\end{proof}

\section{Characters as polynomial generators} \label{char_poly_gen_sec}

In the following discussion, all dual groups will be taken over $\mathbb C$. 

\subsection{The case where $\hat{T}^I$ and $\widehat{\hat{T}^{I}}^{\sigma}$ are connected}

Under this assumption, the groups $\hat{G}^I$ and $\widehat{\hat{G}^{I}}^{\sigma}$ are also connected (see (VI)).

Consider the group $H = \hat{G}^{I}$, with maximal torus $T_H = \hat{T}^{I}$. According to (VII), we can view each element $\tilde{b}_i \in (X_*(T)_I)^\sigma$ as a $\widetilde{\Sigma}_0^{\vee,+}$-dominant weight of $\widehat{\widehat{T_H}^{\sigma}} = \widehat{\widehat{\hat{T}^{I}}^{\sigma}}$, which is a maximal torus in the connected reductive group $\widehat{\widehat{H}^{\sigma}} = \widehat{\widehat{\hat{G}^{I}}^{\sigma}}$.  Also from (VII), the root system of the latter group can be identified with $\widetilde{\Sigma}_0^\vee$. Let $\chi_{\tilde{b}_i}$ denote the character of the unique irreducible representation of $\widehat{\widehat{H}^{\sigma}}$ with highest weight $\tilde{b}_i$. Via the Satake Isomorphism, we can view the elements $\chi_{\tilde{b}_i}\in \mathbb C[(X_*(T)_I)^\sigma]^{W_F}$ as elements in $\mathcal H_K(G)$. Because the weight $\tilde{b}_i$ appears in $\chi_{\tilde{b}_i}$ with multiplicity one, Theorem \ref{main_general} immediately implies the following theorem.

\begin{thm} \label{naive_char_pres}
If $G$ is quasisplit over $F$, and has connected center $Z$ , and satisfies the usual Hypotheses as well as the above connectedness assumptions, then $\mathcal H_K(G)$ is freely generated as an algebra over $\mathcal H_{K_Z}(Z)$ by $\chi_{\tilde{b}_1}, \dots, \chi_{\tilde{b}_n}$.
\end{thm}

\subsection{The general case}

In the general case we continue to assume the usual Hypotheses, but we no longer make the above connectedness assumptions. Then we must use twisted characters in order to get an unconditional result. 

 Let $X_*(T)_I^{+,\sigma} = X^*(\hat{T})_I^{+,\sigma}$ denote the dominant $\sigma$-fixed elements in $X_*(T)_I = X^*(\hat{T})_I$. Write typical elements as $\mu, \lambda \in X_*(T)_I^{+,\sigma}$.  We describe two natural sets of elements in $\mathbb C[X_*(T)_I^\sigma]^{W_F}$. The first consists of the monomial symmetric functions
$$
m_\lambda := \sum_{\nu \in W_F \lambda} e^\nu
$$
where as before $e^\nu$ stands for $\nu$ regarded as an element in the group algebra  $\mathbb C[X_*(T)_I^\sigma]$.  The $m_\lambda$ form a $\mathbb C$-basis for $\mathbb C[X_*(T)_I^\sigma]^{W_F}$. The second consists of the functions
\begin{equation} \label{v_lambda_def}
\chi^\sigma_\lambda := \sum_{\nu \in {\mathcal Wt}(\lambda)^\sigma}{\rm tr}(\sigma \, | \, V_{\lambda}(\nu))\, e^\nu = {\rm Char}(\hat{G}^I \rtimes \sigma \, | \, V_\lambda).
\end{equation}
Here $V_{\lambda}$ is the representation of $\hat{G}^I \rtimes \langle \sigma \rangle$ whose restriction to $\hat{G}^I$ is an irreducible representation of $\hat{G}^I$ with highest weight $\lambda$, and is such that $\sigma$ acts trivially on the extreme weight spaces. We are using the theory of highest weight irreducible representations for the possibly disconnected reductive group $\hat{G}^I$; see for example \cite[$\S5.2$]{Hai18}. The set ${\mathcal Wt}(\lambda)$ denotes the set of $\hat{T}^I$-weights appearing in $V_{\lambda}|_{\hat{G}^I}$, and ${\mathcal Wt}(\lambda)^\sigma$ denotes the set of such weights that are fixed by $\sigma$.

By \cite[Thm.\,7.5]{Hai18}, the two sets $\{m_\lambda\}_{\lambda \in X^*(\hat{T})_I^{+, \sigma}}$ and $\{ \chi^\sigma_\lambda\}_{\lambda \in X^*(\hat{T})_I^{+, \sigma}}$ are related by an upper triangular integer matrix with $1$'s on the diagonal.  Therefore $\{\chi^\sigma_\lambda\}$ is also a $\mathbb C$-basis for the ring $\mathbb C[X^*(\hat{T})_I^\sigma]^{W_F}$. Via the Satake Isomorphism, we may view these as elements in $\mathcal H_K(G)$.

We deduce from Theorem \ref{main_general} the following theorem, which is the main result of this article.

\begin{thm} \label{twisted_char_general}
If $G$ is quasi-split over $F$, has connected center $Z$, and satisfies Hypotheses \textup{(}A\textup{)} and \textup{(}B\textup{)}, then $\mathcal H_K(G)$ is freely generated as an algebra over $\mathcal H_{K_Z}(Z)$ by the $\sigma$-twisted highest-weight characters $\chi^\sigma_{\tilde{b}_1}, \dots, \chi^\sigma_{\tilde{b}_n}$ for the disconnected reductive group $\hat{G}^I \rtimes \langle \sigma \rangle$.
    
\end{thm}

\section{Variants for the Bernstein center} \label{Bern_sec}

\subsection{Centers of deeper level Hecke algebras}

Let $G$ be any connected reductive group over any nonarchimedean local field $F$, and assume $G$ has connected center, denoted $Z$. Let $J \subset G(F)$ be a compact open subgroup. Abbreviate by setting $J_Z = Z \cap J(F)$ and $\mathcal Z_J(G) = Z(\mathcal H_J(G(F)))$. Using appropriate Haar measures, there is a natural homomorphism of $\mathbb C$-algebras
$$
\mathcal H_{J_Z}(Z) \rightarrow \mathcal Z_J(G)
$$
determined by the map $1_{z J_Z} \mapsto 1_{JzJ}$, for each element $z \in Z(F)$.

\medskip

\noindent Question: When is $\mathcal Z_J(G)$ a free polynomial algebra over $\mathcal H_{J_Z}(Z)$?

\medskip

We can reduce this to a question about centers of Bernstein blocks, as follows. Let $\mathfrak R(G)$ be the category of smooth representations of $G(F)$ on complex vector spaces. The Bernstein center $\mathfrak Z(G)$ of $\mathfrak R(G)$ is isomorphic to 
\begin{equation} \label{Bern_limit_def}
\varprojlim_J \mathcal Z_J(G)
\end{equation}
where $J$ ranges over all compact open subgroups of $G(F)$.  This is naturally an algebra over $\varprojlim_J \mathcal H_{J_Z}(Z)$. 

Let $\mathfrak s = [M,\sigma]_G$ be an inertial class indexing a Bernstein block $\mathfrak R_{\mathfrak s}$ in the Bernstein decomposition of the category $\mathfrak R(G)$. Let $\mathfrak Z_{\mathfrak s}$ denote the Bernstein center of the category $\mathfrak R_{\mathfrak s}$. Corresponding to $\mathfrak s$ there is a central idempotent $e_{\mathfrak s}$ in the Bernstein center, and $V \mapsto e_{\mathfrak s}V$ projects a smooth representation $V$ onto its $\mathfrak s$-component.  This projection commutes with the actions of the Bernstein centers of $\mathfrak R(G)$ and $\mathfrak R_{\mathfrak s}$, and results in a ring homomorphism 
$$
\mathfrak Z(G) \rightarrow  \mathfrak Z_{\mathfrak s}.
$$
The induced action of $\varprojlim_J \mathcal H_{J_Z}(Z)$ on $\mathfrak R(G)$ also commutes with $e_{\mathfrak s}$, and hence we see that $\mathfrak Z_{\mathfrak s}$ is naturally an algebra over $\varprojlim_J \mathcal H_{J_Z}(Z)$.  

Let $e \in \mathcal H(G)$ be any idempotent. By a theorem of Roche (\cite[Thm.\,1.10.3.1]{Roc09}), we have an isomorphism of $\mathbb C$-algebras
$$
\mathfrak Z^{\mathfrak{S}_e} := \underset{\mathfrak s \in \mathfrak{S}_e}{\prod} \mathfrak Z_{\mathfrak s} \cong Z(e\mathcal H(G)e),
$$
where $\mathfrak{S}_e$ is the finite set $\mathfrak{S}_e = \{ \mathfrak s \, | \, e \cdot e_\mathfrak s \neq 0\}$. 

To each $J$ we have an idempotent $e_J$ in $\mathcal H(G)$, and $\mathcal Z_J(G) = Z(e_J\mathcal H(G) e_J)$. Thus, to answer the above question for a given $J$, we first rephrase it in an equivalent way in terms of the Bernstein decomposition.

\begin{lem} \label{e_s_lem}
Let $e = e_J$. Consider elements $x_1, \dots, x_n \in \mathcal Z_J(G)$. These elements form a free polynomial generating set for $\mathcal Z_J(G)$ over $\mathcal H_{J_Z}(Z)$ if and only if for each $\mathfrak s \in \mathfrak{S}_e$, $e_{\mathfrak s}\, e \in \mathcal H_{J_Z}(Z)$ and the elements $\{ e_{\mathfrak s}x_i = e_{\mathfrak s}ex_i, ~ 1 \leq i \leq n \}$ form a free polynomial generating set for $\mathfrak Z_{\mathfrak s}$ as an algebra over $e_{\mathfrak s}\mathcal H_{J_Z}(Z)$.
\end{lem}

\begin{proof}
Suppose that $x_1, \dots, x_n$ form a free polynomial generating set for $\mathcal Z_J(G)$ over $\mathcal H_{J_Z}(Z)$. First recall that in a free polynomial ring $R[X_1, \dots, X_n]$ over a commutative ring with identity $R$, any idempotent belongs to $R$.  Hence $e_{\mathfrak s}e$ and $e$ lie in $\mathcal H_{J_Z}(Z)$; this means that $e_{\mathfrak s} \mathcal H_{J_Z}(Z) \subseteq \mathcal H_{J_Z}(Z)$, and further, the independence forces $e_{\mathfrak s}x_i = e_{\mathfrak s}ex_i$ is not zero as $e_{\mathfrak s}e \neq 0$ for ${\mathfrak s} \in \mathfrak{S}_e$. Next, it is clear that $e_{\mathfrak s}x_1, \dots, e_{\mathfrak s}x_n$ generate $\mathfrak Z_{\mathfrak s}$ over $e_{\mathfrak s}\mathcal H_{J_Z}(Z)$.  The elements in this list are algebraically independent, as can be seen as follows. Suppose we have a polynomial $f(X_1, \dots, X_n) \in  e_{\mathfrak s} \mathcal H_{J_Z}(Z)[X_1, \dots, X_n] \subseteq \mathcal H_{J_Z}(Z)[X_1, \dots, X_n]$ such that $f(e_{\mathfrak s}x_1, \dots, e_{\mathfrak s}x_n) = 0$. Since $e_{\mathfrak s}f = f$, we have $f(x_1, \dots, x_n) =0$. The independence of the $x_i$ forces $f = 0$.  

Conversely, assume $e_{\mathfrak s}\,e \in \mathcal H_{J_Z}(Z)$ for each ${\mathfrak s}$, and suppose given a set of elements $x_1, \dots, x_n$ with the stated property for each $\mathfrak s$. Then it is easy to see that they are algebraically independent over $\mathcal H_{J_Z}(Z)$, using $e = \sum_{\mathfrak s \in \mathfrak S_e} e\cdot e_{\mathfrak s}$. Indeed, if $f(X_1, \dots, X_n) \in \mathcal H_{J_Z}(Z)[X_1, \dots, X_n]$ satifies $f(x_1, \dots, x_n) = 0$, then multiplying by the idempotent gives $0 = e_{\mathfrak s}f(x_1, \dots, x_n) = e_{\mathfrak s}f(e_{\mathfrak s}x_1, \dots, e_{\mathfrak s}x_n)$. By the assumption $e_{\mathfrak s} f = 0$ and summing over ${\mathfrak s}$ and using $ef = f$, we obtain $f = 0$. If an element $z \in \mathcal Z_J(G)$ is given, there exist polynomials $h_{\mathfrak s}(X_1, \dots X_n) \in e_{\mathfrak s}\mathcal H_{J_Z}(Z)[X_1, \dots, X_n] \subseteq \mathcal H_{J_Z}(Z)[X_1, \dots, X_n]$ such that $e_{\mathfrak s}z = h_{\mathfrak s}(e_{\mathfrak s} x_1, \dots, e_{\mathfrak s} x_n)$. Thus we see that $z = \sum_{\mathfrak s \in \mathfrak S_e} h_{\mathfrak s}(e_{\mathfrak s} x_1, \dots, e_{\mathfrak s}x_n)$. As each $e_\mathfrak s x_i \in \mathcal H_{J_Z}(Z)[x_1, \dots, x_n]$, this shows that the elements $x_1, \dots, x_n$ form a free polynomial generating set for $\mathcal Z_J(G)$ over $\mathcal H_{J_Z}(Z)$.
\end{proof}

Thus to answer the initial question for all $J$, it would be necessary to answer the following question.

\medskip

\noindent Question: Given $e = e_J$ and ${\mathfrak s} \in \mathfrak S_e$, when is $\mathfrak Z_{\mathfrak s}$ a free polynomial algebra over $e_{\mathfrak s} \mathcal H_{J_Z}(Z)$?

\medskip

To bring in our earlier techniques, from now on we assume $G$ is quasisplit over $F$. Our first goal is to prove that our previous results provide an answer to this question when $J$ is any parahoric subgroup and $e = e_J$. Then $\mathfrak S_e$ consists of one element, $\mathfrak s = [T,1]_G$. Let $\mathcal I \supset J$ be any Iwahori subgroup. By the Bernstein isomorphism $\mathcal Z_J(G) \cong \mathcal Z_{\mathcal I}(G)$ (see \cite[Thm.\,3.1.1]{Hai09}), we may assume $J = \mathcal I$. For simplicity, we will now assume that $G$ is unramified over $F$. Then the action of the Bernstein center on the Iwahori block factors through its quotient $Z(\mathcal H_{\mathcal I}(G))=:\mathcal Z_{\mathcal I}(G)$ (recall the transition maps in (\ref{Bern_limit_def}) are surjective, as follows from \cite[Thm.\,1.10.3.1]{Roc98}). Moreover, we see that $\mathfrak Z_{\mathfrak s} = Z(\mathcal H_{\mathcal I}(G))$, by  \cite[Thm.\,1.10.3.1]{Roc98} with $e = 1_{\mathcal I}$. Thus we are asking when $\mathcal Z_{\mathcal I}(G)$ is a free polynomial algebra over $\mathcal H_{\mathcal I_Z}(Z)$.  Since $\mathcal I_Z = K_Z$, the Bernstein isomorphism (see e.g.\,\cite[Thm.\,3.1.1]{Hai09}) gives us an isomorphism $\mathcal H_{K}(G) \cong \mathcal Z_{\mathcal I}(G)$ as $\mathcal H_{K_Z}(Z)= \mathcal H_{\mathcal I_Z}(Z)$-algebras.  Hence Theorem \ref{main_general} provides a reasonable answer to the above Question for the Iwahori block.

\subsection{Principal series Bernstein blocks: unramified case}

Our next goal is to study the same question for principal series blocks $\mathfrak s = [T, \chi]$, where $\chi: T(F) \rightarrow \mathbb C^\times$ is any smooth character.

In what follows, we need to assume that the residue characteristic of $F$ is coprime with $|W_E|$. We will also assume ${\rm char}(F) =0$ in order to avoid relying on results which are not firmly established in the literature in the positive characteristic setting  (although in principle, everything we state here should work in the positive characteristic cases). It is now convenient to denote the connected center of $G$ by $Z(G)$. Let $A$ denote a maximal $F$-split torus in $G$. Let $T=C_G(A)$ denote a maximal torus of $G$ and let $B=TU$ denote a Borel subgroup of $G$ containing $T$. Assume $G$ splits over $E$, where $E/F$ is a finite unramified field extension. Let $\theta$ be a generator of $\textnormal{Gal}(E/F)$. Changing our previous notation, we denote the relative Weyl group of $G$ by $W$ and the absolute Weyl group of $G$ by $W_E$. Note that $W=(W_E)^{\theta}$.

Let $\chi$ be a smooth complex character on $^0T := T(F)_1$, the maximal open compact subgroup of $T(F)$.  We use $[{^0T},{\chi}]_G$ to index the corresponding Bernstein block $\mathfrak{s}$. (This is a slight abuse of notation: usually, we use the symbol $[T,\tilde{\chi}]_G$ to index such a block, where $\tilde{\chi}$ is a complex character on $T(F)$ extending $\chi$.) Let $W_{\chi}:=\{w\in W\;|\; {^w\chi}=\chi\}$. Let $\chi_E:=\chi\circ N$ be a character on $^0T(E)$, where $N$ denotes the norm map from $^0T(E)$ to $^0T$. Similarly, we can define $W_{\chi_E}:=\{w\in W_E\;|\;{^w\chi_E}=\chi_E\}$. We have the following lemma:
\begin{lem}
    Let $W_{\chi}$ and $W_{\chi_E}$ be the groups defined above. Then we have
    $$W_{\chi}=(W_{\chi_E})^{\theta}.$$
\end{lem}
\begin{proof}
    Choose an arbitrary element $w\in W_{\chi}\subset W$. Then by $W=(W_E)^{\theta}$, we can naturally view $w$ as an element in $W_E$. Now for any $t\in {^0T(E)}$, we can see that 
    $$^w\chi_E(t)=\chi_E(wtw^{-1})=\chi\circ N(wtw^{-1})={^w\chi}(N(t))=\chi(N(t))=\chi_E(t).$$
    Therefore, we have $w\in (W_{\chi_E})^{\theta}$.

    Now choose an arbitrary element $w\in (W_{\chi_E})^{\theta}$. We can naturally view $w$ as an element in $W$. By \cite[Lemma 8.2.1]{Hai12}, the norm map $N:{^0T(E)}\rightarrow {^0T}$ is surjective. Therefore, for any $t\in {^0T}$, we can find $t'\in {^0T(E)}$ such that $N(t')=t$. Now for any $t\in {^0T}$, we have
    $$^w\chi(t)=\chi(wtw^{-1})=\chi\circ N(wt'w^{-1})=\chi_E(wt'w^{-1})={^w\chi_E}(t')=\chi_E(t')=\chi(t).$$
    Therefore, we have $w\in W_{\chi}$. The proof is complete.
\end{proof}

Let $\Phi_E(G,T)$ denote the absolute root system of $G$. We define the following sub-root system:
$$\Phi_{\chi_E}=\{\alpha\in \Phi_E(G,T)\;|\; \chi_E\circ\alpha^{\vee}|_{\mathcal{O}_E^{\times}}=1\}.$$
Let $\Phi_{\chi_E}^+=\Phi_{\chi_E}\cap \Phi_E(G,T)^+$. Note that $\Phi_{\chi_E}^+$ is stable under the action of $\theta$. Thus, we can define a quasi-split unramified reductive group $H$ over $F$ with maximal torus $T$, such that $H$ is split over $E$ and the absolute root system $\Phi_E(H,T)$ of $H$ is exactly $\Phi_{\chi_E}$. Let $W_H$ (resp.,\,$W_{H_E}$) denote the relative (resp.,\,absolute) Weyl group of $H$. Note that $W_H=(W_{H_E})^{\theta}$. Since $Z(G)$ is connected, $Z(G_E)$ is also connected. Because the group $G_E$ is split with connected center, arguments from \cite[\S 8]{Roc98} show that $W_{\chi_E}=W_{H_E}$. By taking the Galois invariants, we have
\begin{equation}\label{1}
W_H=(W_{H_E})^{\theta}=(W_{\chi_E})^{\theta}=W_{\chi}.
\end{equation}

By \cite[\S 4]{Li26}, for the principal Bernstein block $\mathfrak{s}$, we have a corresponding Kim--Yu datum 
$$\Sigma:=((\vec{G},M^d),(y,\{\iota\}),\vec{r},(K_{M^d},\rho_{M^d}),\vec{\phi})$$
and a type $(J_{\mathfrak{s}},\rho_{\mathfrak{s}})$ constructed from the above datum. If the corresponding Bernstein block is clear, we will omit $\mathfrak{s}$ from the subscript. Therefore, we simply denote the type of $\mathfrak{s}=[{^0T},{\chi}]_G$ by $(J,\rho)$. Define the corresponding Hecke algebra $\mathcal H(G,\rho)$ as follows:
$$\mathcal H(G,\rho):=\{f\in \mathcal{H}(G)\;|\;f(j_1gj_2)=\rho(j_1)^{-1}f(g)\rho(j_2)^{-1},\forall j_1,j_2\in J,\forall g\in G\}.$$
Let $\mathcal Z(G,\rho)$ denote the center of $\mathcal{H}(G,\rho)$. By the proof of \cite[$\S 3$]{Hai12} (using that we can find a $W_\chi$-invariant extension of $\chi$ to a character $\tilde{\chi}: T(F) \rightarrow \mathbb C^\times$, the argument being analogous to the split case explained in \cite[Rem.\,9.2.4]{HR12}), together with (\ref{1}), we get 
$$\mathcal Z(G,\rho)\simeq \mathbb
C[X_*(A)]^{W_{\chi}}\simeq \mathbb{C}[X_*(A)]^{W_H}.$$
We have the following proposition:
\begin{prop} \label{H_version}
    Let $H$ be the $F$-unramified group constructed above. Then we have
    \begin{equation}\label{5}
    \mathcal Z(G,\rho)\simeq \mathbb{C}[X_*(A)]^{W_H}.
    \end{equation}
    The center of $H$ is connected if and only if $\mathbb Z[\Phi_{G_E}]/\mathbb{Z}\Phi_{\chi_E}$ is torsion-free. Moreover, Hypothesis \textup{(}B\textup{)} holds for $H$ if and only if $X^*(A)/\mathbb{Z}\{\alpha|_A:\alpha\in \Phi_{\chi_E}\}$ is free.
\end{prop}
\begin{proof}
    Let $Z(H)$ denote the center of $H$. We only need to prove the connectedness statement of $Z(H)$. Since the connectedness of a group is unchanged under base change, we can base change to $E$. Note that $Z(H_E)$ is connected if and only if $X^*(T_E)/\mathbb Z[\Phi_{H_E}]=X^*(T_E)/\mathbb{Z}\Phi_{\chi_E}$ is torsion-free. The connectedness of $Z(G_E)$ implies that $X^*(T_E)/\mathbb Z[\Phi_{G_E}]$ is torsion-free. Therefore, $Z(H)$ is connected if and only if $\mathbb Z[\Phi_{G_E}]/\mathbb{Z}\Phi_{\chi_E}$ is torsion-free. The second statement follows directly from Corollary \ref{equivalent (B)}. The proof is complete.
\end{proof}

With this foregoing material in hand, it is a consequence of Theorem \ref{main_general} that for ${\mathfrak s}$ as above, the ring $\mathfrak Z_{\mathfrak s}$ is a free polynomial algebra over $\mathcal H_{Z_{\mathcal I_H}}(Z(H))$ if $H$ satisfies the torsion-free hypotheses in Proposition \ref{H_version}.  However, we can also show that the Question posed earlier in this section has a {\bf negative} answer in general. We expect that it is negative for {\em any} proper subgroup of $\mathcal I$.  Here we demonstrate this in the case of $J = \mathcal I^+$, the pro-unipotent radical of an Iwahori subgroup $\mathcal I$. 

\medskip

\noindent {\bf Example:} Let $G$ be any unramified group of adjoint type. Let $\chi$ be a {\bf regular} character of $^0T$ of depth-zero, let $\mathfrak s = [\,^0T, \chi]$, and let $H$ be the corresponding connected reductive group; note it is a torus and $W_H = \{1\}$. Let $J = \mathcal I^+$, for an Iwahori subgroup in good position with respect to $T$ (meaning $^0T  = T(F) \cap \mathcal I$). Then using Lemma \ref{e_s_lem}, we see that $\mathcal Z_{\mathcal I^+}(G)$ is {\bf not} a free polynomial algebra over $\mathbb C$, as $\mathfrak Z_{\mathfrak s} \cong \mathbb C[X_*(A)]$ is {\bf not} a free polynomial algebra.

\section{Counterexamples without Hypothesis (B)} \label{counter_eg}

We give two examples showing that Hypothesis (B) cannot in general be removed from the polynomial statement. In particular, for unramified groups, the conclusion of Theorem \ref{main_general} will fail in general if we do not assume Hypothesis (B) is satisfied.

We assume the residue characteristic of $F$ is not $2$, and let $E/F$ be the unramified quadratic extension. We write $\sigma$ for the generator of $\Gal(E/F)$ and $\bar{g}:=\sigma(g)$ for any $g\in G(E)$, where $G$ is an arbitrary reductive group over $F$. Let
$$U_1=\mathrm{Res}^1_{E/F}\mathbb{G}_m$$
denote the norm-one torus. Therefore, $X_*(U_1)\simeq \mathbb{Z}$, with $\sigma$ acting by $-1$. In particular, $U_1(F)=\{x\in E\mid x\bar{x}=1\}$ is compact.

\subsection{A counterexample of type $A_1\times A_1$}\label{A1xA1_eg}

Let $U=U(1,1)$ be the quasi-split unitary group attached to the matrix
$$J=\begin{pmatrix} 0 & 1 \\ 1 & 0 \end{pmatrix}.$$
In other words,
$$U(F):=\{g\in \mathrm{GL}_2(E)\mid \bar{g}^tJg=J\}.$$
Set
$$G=\frac{U\times \mathrm{SL}_2}{D},$$
where
$$D=\{(I_2,I_2),(-I_2,-I_2)\}.$$

The group $G$ is quasi-split and splits over the unramified extension $E/F$, hence is unramified. Its center is
$$Z(G)=\frac{U_1\times\mu_2}{D}\simeq U_1,$$
where the isomorphism is induced by
$$(z,s)\longmapsto zs.$$
In particular, $Z(G)$ is connected. Since $U_1(F)\subset \mathcal{O}_E^{\times}$ is compact, for a hyperspecial subgroup $K\subset G(F)$, we have $Z(G)(F)\subset K$ and therefore $\mathcal{H}_{K_Z}(Z)=\mathbb{C}$. We now compute $\mathcal H_K(G)$.

Let $T_U\subset U$ be the diagonal maximal torus. Its $F$-points are
$$T_U(F)=\left\{
\begin{pmatrix}
a & 0\\
0 & \overline{a}^{-1}
\end{pmatrix}
\mid
a\in E^\times
\right\}.$$
Let $T_2\subset\mathrm{SL}_2$ denote the diagonal maximal torus, and set
$T=\frac{T_U\times T_2}{D}$. Then $T$ is a maximal torus of $G$.

Over $E$, the torus $T_U\times T_2$ is isomorphic to $\mathbb{G}_m^3$. Write its coordinates as $(t_1,t_2,t_3)$. A character
$t_1^{m_1}t_2^{m_2}t_3^{m_3}$ descends to the quotient by $D$ if and only if it is trivial on $(-1,-1,-1)$, i.e. if and only if
$$m_1+m_2+m_3\equiv0\pmod 2.$$
Thus
$$X^*(T)=\left\{(m_1,m_2,m_3)\in\mathbb{Z}^3:m_1+m_2+m_3\equiv0\pmod 2\right\}.$$
Taking the dual lattice gives
$$X_*(T)=\mathbb{Z}^3+\mathbb{Z}\left(\frac{1}{2},\frac{1}{2},\frac{1}{2}\right).$$

The nontrivial Galois element acts on the diagonal torus of $U(E)$ by
$$(t_1,t_2)\longmapsto(\bar{t}_2^{-1},\bar{t}_1^{-1}),$$
while it acts trivially on the $\mathrm{SL}_2$-factor. Therefore, the Galois action on $X_*(T)$ is
$$\sigma(x_1,x_2,x_3)=(-x_2,-x_1,x_3).$$

Since $E/F$ is unramified, inertia acts trivially. The cocharacter lattice of the maximal $F$-split torus $A\subset T$ is $X_*(A)=X_*(T)^\sigma$. The fixed-point condition is
$$x_2=-x_1.$$
Hence
$$X_*(A)=\left\{(x,-x,z):(x,-x,z)\in\mathbb{Z}^3+\mathbb{Z}\left(\frac{1}{2},\frac{1}{2},\frac{1}{2}\right)\right\}.$$
Define $a=2x, b=2z$. Then $a,b\in\mathbb{Z}$, and they must be the same modulo $2$. Therefore,
$$X_*(A)\simeq\left\{(a,b)\in\mathbb{Z}^2:a+b\equiv 0\pmod 2\right\}.$$

The relative Weyl group is generated by the Weyl reflections coming from $U$ and $\mathrm{SL}_2$. For the $U$-factor, the matrix
$$w_U=
\begin{pmatrix}
0 & 1\\
-1 & 0
\end{pmatrix}$$
belongs to $\mathrm{SU}_2(F)\subset U(F)$ and normalizes the diagonal torus. Its conjugation action exchanges the two diagonal coordinates. Therefore, it acts on $X_*(A)$ by $s_1(a,b)=(-a,b)$. Similarly, the standard Weyl representative
$$w_2=
\begin{pmatrix}
0 & 1\\
-1 & 0
\end{pmatrix}\in\mathrm{SL}_2(F)$$
inverts the diagonal torus of the second factor, and hence acts by $s_2(a,b)=(a,-b)$. Consequently, $W\simeq(\mathbb{Z}/2\mathbb{Z})^2$, and it acts on $X_*(A)$ by independent sign changes. The Satake isomorphism therefore gives
$$\mathcal{H}_K(G) \simeq\mathbb C[X_*(A)]^{(\mathbb{Z}/2)^2}.$$

To compute this invariant ring, embed $X_*(A)$ in $\mathbb{Z}^2$ and set
$$R=\mathbb{C}[z_1^{\pm1},z_2^{\pm1}].$$
The group algebra $\mathbb{C}[X_*(A)]$ is the set of linear combinations of the Laurent monomials $z_1^az_2^b$ for which $a+b$ is even. Consequently,
$$\mathbb{C}[X_*(A)]^W=(R^{\epsilon})^W,$$
where
$$\epsilon(z_1,z_2)=(-z_1,-z_2).$$
The two Weyl reflections act by
$$z_1\longmapsto z_1^{-1},\qquad z_2\longmapsto z_2^{-1},$$
respectively. Since the $\epsilon$-action commutes with the Weyl group action, we can exchange the order of $W$ and $\epsilon$ and get 
$$\mathbb{C}[X_*(A)]^W=(R^W)^{\epsilon}=\mathbb{C}[X,Y]^{\epsilon},$$
where $X=z_1+z_1^{-1}$ and $Y=z_2+z_2^{-1}$. Here $\epsilon(X)=-X$ and $\epsilon(Y)=-Y$. Consequently, we have
\begin{equation}
\mathbb{C}[X_*(A)]^W=\mathbb{C}[X,Y]^{\epsilon}=\mathbb{C}[X^2,XY,Y^2],
\end{equation}
which is not a polynomial ring.

Finally, this example does not satisfy Hypothesis (B). To see this directly, write
$$X_*(Z(G))=\mathbb{Z}\ell,\qquad\ell=(1,1,0)\in X_*(T).$$
Since $\sigma(\ell)=-\ell$, we have
$$X_*(Z(G))_{\Gamma}=X_*(Z(G))_{\sigma}\simeq\mathbb{Z}/2\mathbb{Z},$$
and the class of $\ell$ is nonzero.

On the other hand, let $h=(
\frac{1}{2},\frac{1}{2},\frac{1}{2})\in X_*(T)$. Then we have
$$\sigma(h)-h=\left(-\frac{1}{2},-\frac{1}{2},\frac{1}{2}\right)-\left(
\frac{1}{2},\frac{1}{2},\frac{1}{2}\right)=-\ell.$$
Therefore, $(\sigma-1)h=-\ell$, which implies that the class of $\ell$ is $0$ in $X_*(T)_{\sigma}=X_*(T)_{\sigma}$. Therefore,
$$X_*(Z(G))_{\Gamma}\longrightarrow X_*(T)_{\Gamma}$$
is not injective, and Hypothesis (B) fails.

\subsection{A counterexample with irreducible root system of type $B_3$} \label{B3_eg}

We now give a counterexample whose absolute root system is irreducible. 
This example was produced with the aid of a LLM working with the previous example produced by the authors.

We first recall the split groups $\mathrm{SO}_{7}$ and $\mathrm{Spin}_{7}$. Let
$$
J_7=
\begin{pmatrix}
0&0&0&0&0&0&1\\
0&0&0&0&0&1&0\\
0&0&0&0&1&0&0\\
0&0&0&1&0&0&0\\
0&0&1&0&0&0&0\\
0&1&0&0&0&0&0\\
1&0&0&0&0&0&0
\end{pmatrix}.
$$
Since the residue characteristic of $F$ is different from $2$, the quadratic form
$$
q(v)=\frac12{}^tvJ_7v
$$
is nondegenerate and split of dimension $7$. The corresponding split special orthogonal group is the algebraic $F$-group defined by
$$
\mathrm{SO}_{7}(R)=\left\{g\in\mathrm{SL}_{7}(R):{}^tgJ_7g=J_7\right\}
$$
for every $F$-algebra $R$.

Associated with the quadratic space $(F^7,q)$ is its Clifford algebra $C(F^7,q)$ and its even Clifford algebra $C^{+}(F^7,q)$. The spin group $\mathrm{Spin}_{7}=\mathrm{Spin}(F^7,q)$ is a connected semisimple algebraic $F$-group contained in the group of units of $C^{+}(F^7,q)$. Conjugation on $F^7\subset C(F^7,q)$ induces a central isogeny of algebraic groups
$$
1\longrightarrow\mu_2\longrightarrow\mathrm{Spin}_{7}\longrightarrow\mathrm{SO}_{7}\longrightarrow1.
$$
Thus $\mathrm{Spin}_{7}$ is the split simply connected group of type $B_3$, whereas $\mathrm{SO}_{7}$ is the split adjoint group of type $B_3$. In particular,
$$
Z(\mathrm{Spin}_{7})\simeq\mu_2.
$$

Let $H=\mathrm{Spin}_{7}$, and identify $Z(H)$ with $\mu_2$. Let
$$
D=\Delta\mu_2\subset U_1\times H
$$
be the diagonally embedded central subgroup, and define
$$
G=\frac{U_1\times H}{D}.
$$
The group $G$ is quasi-split and splits over the unramified extension $E/F$: the group $H$ is already split over $F$, while $U_1$ splits over $E$. Hence $G$ is unramified.

The center of $G$ is
$$
Z(G)=\frac{U_1\times\mu_2}{D}.
$$
The homomorphism
$$
U_1\times\mu_2\longrightarrow C,\qquad (z,\epsilon)\longmapsto z\epsilon
$$
has kernel $D$, and hence induces an isomorphism of algebraic $F$-groups
$$
Z(G)\simeq U_1.
$$
Thus $Z(G)$ is connected.

Moreover, the homomorphism
$$
H\longrightarrow G,\qquad h\longmapsto[(1,h)]
$$
is injective, since $\{1\}\times H$ intersects $D$ trivially. Its image is the derived subgroup of $G$. Indeed, the quotient of $G$ by the image of $H$ is a torus, while $H$ is semisimple and equal to its own derived subgroup. Therefore
$$
G_{\mathrm{der}}\simeq\mathrm{Spin}_{7}.
$$
In particular, the absolute root system of $G$ is irreducible of type $B_3$.

Let $K\subset G(F)$ be the hyperspecial subgroup coming from the standard unramified integral model. Since
$$
U_1(F)=\{z\in E^\times:z\bar z=1\},
$$
every $z\in U_1(F)$ has valuation zero, and hence $U_1(F)=U_1(\mathcal{O}_F)$. Under the isomorphism $Z(G)\simeq U_1$, it follows that
$$
Z(G)(F)\subset K.
$$
Thus, writing $K_Z=K\cap Z(G)(F)$, we have
$$
K_Z=Z(G)(F)
$$
and consequently
$$
\mathcal{H}_{K_Z}(Z(G)(F))=\mathbb{C}.
$$

We now compute the spherical Hecke algebra of $G$ by the Satake isomorphism. Let $T_H\subset H=\mathrm{Spin}_{7}$ be a split maximal torus. We use the standard realization of the root system $B_3$ in $\mathbb{R}^3$ with coordinate vectors $e_1,e_2,e_3$. The roots are
$$
\Phi=\{\pm e_i,\ \pm e_i\pm e_j:1\leq i<j\leq3\}.
$$
Choose the simple roots
$$
\alpha_1=e_1-e_2,\qquad \alpha_2=e_2-e_3,\qquad \alpha_3=e_3.
$$
The corresponding simple coroots are
$$
\alpha_1^\vee=e_1-e_2,\qquad \alpha_2^\vee=e_2-e_3,\qquad \alpha_3^\vee=2e_3.
$$
Since $H=\mathrm{Spin}_{7}$ is simply connected, the cocharacter lattice of $T_H$ is the coroot lattice. Hence
$$
X_*(T_H)=\mathbb{Z}(e_1-e_2)+\mathbb{Z}(e_2-e_3)+\mathbb{Z}(2e_3).
$$
Equivalently,
$$
X_*(T_H)=\Lambda:=\left\{(a_1,a_2,a_3)\in\mathbb{Z}^3:a_1+a_2+a_3\equiv0\pmod 2\right\}.
$$
Indeed, each of the three simple coroots has even coordinate sum, so the left hand side is contained in $\Lambda$. Conversely, if $(a_1,a_2,a_3)\in\Lambda$, then
$$
(a_1,a_2,a_3)=a_1(e_1-e_2)+(a_1+a_2)(e_2-e_3)+\frac{a_1+a_2+a_3}{2}(2e_3),
$$
and the last coefficient is integral.

For later use, we also describe the character lattice of $T_H$. The fundamental weights for $B_3$ are
$$
\omega_1=e_1,\qquad \omega_2=e_1+e_2,\qquad \omega_3=\frac12(e_1+e_2+e_3).
$$
Since $H$ is simply connected, its character lattice is the full weight lattice
$$
X^*(T_H)=P=\mathbb{Z}^3+\mathbb{Z}\left(\frac12,\frac12,\frac12\right).
$$
The root lattice of $B_3$ is $\mathbb{Z}^3$, and therefore
$$
P/\mathbb{Z}^3\simeq\mathbb{Z}/2\mathbb{Z}.
$$
This quotient identifies the center of $\mathrm{Spin}_{7}$ with $\mu_2$: if $\zeta$ denotes its nontrivial element, then an integral weight is trivial on $\zeta$, whereas a weight in the nontrivial coset $\mathbb{Z}^3+(\frac12,\frac12,\frac12)$ takes the value $-1$ on $\zeta$.

Let
$$
T=\frac{U_1\times T_H}{D}.
$$
Then $T$ is a maximal torus of $G$. We now determine its cocharacter lattice explicitly. Let $\ell$ be a generator of $X_*(U_{1,E})\simeq\mathbb{Z}$, so that
$$
\sigma(\ell)=-\ell.
$$
Before quotienting by $D$, the cocharacter lattice is
$$
M_0=\mathbb{Z}\ell\oplus\Lambda.
$$
The character lattice of $U_{1,E}\times (T_H)_E$ is $\mathbb{Z}\oplus P$. A character $(m,\lambda)\in\mathbb{Z}\oplus P$ descends to $T_E$ if and only if it is trivial on the diagonal element $(-1,\zeta)$. If $\lambda\in\mathbb{Z}^3$, then $\lambda(\zeta)=1$, while if $\lambda\in\mathbb{Z}^3+(\frac12,\frac12,\frac12)$, then $\lambda(\zeta)=-1$. Hence $(m,\lambda)$ descends if and only if $m$ is even in the first case and odd in the second case.

Define
$$
h=\frac12\ell+e_1.
$$
Although $e_1\notin\Lambda$, we have $2e_1\in\Lambda$, and hence
$$
2h=\ell+2e_1\in M_0.
$$
We claim that
$$
X_*(T)=M_0+\mathbb{Z}h.
$$
Indeed, let $(m,\lambda)$ be a character descending to $T_E$. Its pairing with $h$ is
$$
\langle(m,\lambda),h\rangle=\frac{m}{2}+\lambda_1,
$$
where $\lambda_1$ denotes the first coordinate of $\lambda$. If $\lambda$ is integral, then $m$ is even and the displayed quantity is integral. If $\lambda$ is half-integral, then $m$ is odd and both $m/2$ and $\lambda_1$ are half-integers, so their sum is again integral. Thus $h$ belongs to the dual lattice $X_*(T)$. Since the character lattice of $T$ has index $2$ in $\mathbb{Z}\oplus P$, its dual lattice contains $M_0$ with index $2$. Since $h\notin M_0$ but $2h\in M_0$, this proves
$$
X_*(T)=\left(\mathbb{Z}\ell\oplus\Lambda\right)+\mathbb{Z}h.
$$

The Galois action is trivial on $\Lambda$, because $H$ is split, while
$$
\sigma(\ell)=-\ell.
$$
Therefore
$$
\sigma(h)=-\frac12\ell+e_1=h-\ell.
$$
Let
$$
m=a\ell+\lambda+kh\in X_*(T),
$$
where $a,k\in\mathbb{Z}$ and $\lambda\in\Lambda$. Then
$$
\sigma(m)=(-a-k)\ell+\lambda+kh.
$$
Thus $m$ is fixed by $\sigma$ if and only if
$$
2a+k=0.
$$
In particular, $k$ is even. Writing $k=2r$ and $a=-r$, we obtain
$$
m=\lambda+2re_1.
$$
Since $2e_1\in\Lambda$, this lies in $\Lambda$. Conversely, every element of $\Lambda$ is fixed by $\sigma$. Hence
$$
X_*(T)^\sigma=\Lambda.
$$

The image of $T_H$ in $G$ is a split torus of dimension $3$, and its cocharacter lattice is precisely $\Lambda$. Thus it is a maximal $F$-split torus of $G$; we denote it by $A$. Consequently,
$$
X_*(A)=\Lambda.
$$

Since the central torus $U_1$ contributes no roots, the relative Weyl group of $G$ with respect to $A$ is the Weyl group of the split group $\mathrm{Spin}_{7}$. Therefore
$$
W:=W(G,A)=W(B_3)\simeq(\mathbb{Z}/2\mathbb{Z})^3\rtimes S_3,
$$
and it acts on $\Lambda\subset\mathbb{Z}^3$ by arbitrary permutations and independent sign changes of the three coordinates.

The Satake isomorphism gives
$$
\mathcal{H}_K(G(F))\simeq\mathbb{C}[X_*(A)]^W=\mathbb{C}[\Lambda]^W.
$$
We now compute this invariant ring explicitly. Set
$$
R=\mathbb{C}[z_1^{\pm1},z_2^{\pm1},z_3^{\pm1}].
$$
Since $\Lambda$ consists of the triples with even coordinate sum, we have
$$
\mathbb{C}[\Lambda]=R^\iota,
$$
where
$$
\iota(z_1,z_2,z_3)=(-z_1,-z_2,-z_3).
$$
The subgroup $(\mathbb{Z}/2\mathbb{Z})^3\subset W$ acts by the independent inversions
$$
z_i\longmapsto z_i^{-1}\qquad (1\leq i\leq3).
$$
Set
$$
x_i=z_i+z_i^{-1}\qquad (1\leq i\leq3).
$$
Then
$$
R^{(\mathbb{Z}/2\mathbb{Z})^3}=\mathbb{C}[x_1,x_2,x_3].
$$
The remaining subgroup $S_3$ permutes $x_1,x_2,x_3$, so
$$
R^W=\mathbb{C}[s_1,s_2,s_3],
$$
where
$$
s_1=x_1+x_2+x_3,\qquad s_2=x_1x_2+x_1x_3+x_2x_3,\qquad s_3=x_1x_2x_3.
$$
Since the involution $\iota$ commutes with the Weyl group action, we have
$$
\mathbb{C}[\Lambda]^W=(R^\iota)^W=(R^W)^\iota.
$$
Moreover,
$$
\iota(s_1)=-s_1,\qquad \iota(s_2)=s_2,\qquad \iota(s_3)=-s_3.
$$
Therefore
$$
\mathbb{C}[\Lambda]^W=\mathbb{C}[s_2,s_1^2,s_1s_3,s_3^2],
$$
which is not a polynomial ring.

Finally, this example does not satisfy Hypothesis {\rm (B)}. Under the identification $Z(G)\simeq U_1$, we have
$$
L:=X_*(Z(G))=\mathbb{Z}\ell,
$$
with
$$
\sigma(\ell)=-\ell.
$$
Since inertia acts trivially, we have
$$
L_\Gamma=L_\sigma=\frac{\mathbb{Z}\ell}{2\mathbb{Z}\ell}\simeq\mathbb{Z}/2\mathbb{Z},
$$
and the class of $\ell$ is nonzero. On the other hand, the element
$$
h=\frac12\ell+e_1\in X_*(T)
$$
satisfies
$$
\sigma(h)-h=-\ell.
$$
Thus
$$
\ell\in(\sigma-1)X_*(T),
$$
so the class of $\ell$ maps to zero in $X_*(T)_\Gamma=X_*(T)_\sigma$. Consequently,
$$
X_*(Z(G))_\Gamma\longrightarrow X_*(T)_\Gamma
$$
is not injective, and Hypothesis {\rm (B)} fails.

\section{Unitary groups} \label{unitary_sec}

As in the previous section, let $E/F$ be a quadratic unramified field extension, $\sigma$ be the nontrivial element in $\mathrm{Gal}(E/F)$ and define $\bar{b}:=\sigma(b)$. In this section, we will compute the structure of the spherical Hecke algebra of unitary groups.

\subsection{$\mathrm{U}_n$ for odd $n$}

Let $n=2k+1$ be an odd integer, and $G:=\mathrm{U}_n$ be the quasi-split unramified unitary group corresponding to the field extension $E/F$. Define $J_n:=\begin{pmatrix}
    & & 1 \\ & \iddots & \\ 1& &
\end{pmatrix}$. Then we have 
$$G(F)=\left\{ g\in \mathrm{GL}_n(E)\mid \bar{g}=\mathrm{Ad}(J_n)g^{-t}\right\}.$$
Fix the maximal torus
$$T(F)=\left\{\mathrm{diag}(a_1,\dots,a_k,b,\bar{a}_k^{-1},\dots,\bar{a}_1^{-1}):a_i\in E^{\times},b\in E^1\right\},$$
where $E^1=\left\{b\in E:b\bar{b}=1\right\}$, and the maximal split torus
$$A(F)=\left\{\mathrm{diag}(a_1,\dots,a_k,1,a_k^{-1},\dots,a_1^{-1}):a_i\in F^{\times}\right\}$$
contained in $T(F)$. Note that $A\simeq \mathbb{G}_m^k$ and $X^*(A)\simeq \mathbb{Z}^k$. The relative roots $\alpha_i(a)=a_i/1$ give a basis of $X^*(A)$. In other words, $X^*(A)/\mathbb{Z}[\Phi_F]=0$. By Corollary \ref{equivalent (B)}, $G$ satisfies Hypothesis (B).

Now we compute the explicit structure of the spherical Hecke algebra of $G$. Note that $X_*(A)\simeq \mathbb{Z}^k$, and let $h_1,\dots,h_k$ denote the standard basis of $X_*(A)$. The relative Weyl group is $W\simeq (\mathbb{Z}/2\mathbb{Z})^k\rtimes S_k$. The $(\mathbb{Z}/2\mathbb{Z})^k$ acts on $X_*(A)$ by sending $h_i$ to $-h_i$, and $S_k$ acts on $X_*(A)$ by permuting $h_1,\dots, h_k$. Let $X_i:=e^{h_i}+e^{-h_i}$. Therefore,
$$\mathcal{H}_K(G(F))\simeq \mathbb{C}[X_*(A)]^W\simeq\mathbb{C}[X_1,...,X_k]^{S_k},$$
which is a free polynomial algebra. Note that the center of $G(F)$ is compact, which implies that the spherical Hecke algebra of its center is $\mathbb{C}$. 

\subsection{$\mathrm{U}_n$ for $n$ even}

Let $n=2k$ be an even integer, and $G:=\mathrm{U}_n$ be the quasi-split unramified unitary group corresponding to the field extension $E/F$. Similar to the odd case, we fix the maximal torus
$$T(F)=\left\{\mathrm{diag}(a_1,\dots,a_k,\bar{a}_k^{-1},\dots,\bar{a}_1^{-1}):a_i\in E^{\times}\right\}$$
and the maximal split torus
$$A(F)=\left\{\mathrm{diag}(a_1,\dots,a_k,a_k^{-1},\dots,a_1^{-1}):a_i\in F^{\times}\right\}$$
contained in $T(F)$. Note that $Z(G)(F)$ is still compact, so the spherical Hecke algebra of its center is $\mathbb{C}$.

Since $A\simeq \mathbb{G}_m^k$, $X^*(A)\simeq \mathbb{Z}^k$. Let $l_1,\dots,l_k$ denote the standard basis of $X^*(A)$, where for any $a=\mathrm{diag}(a_1,\dots,a_k,a_k^{-1},\dots,a_1^{-1})\in A(F)$, $l_i(a)=a_i$. The relative roots are simply the restriction of absolute roots to the maximal split torus $A$. Let $\alpha_i=l_i-l_{i+1}$ for $1\leq i\leq k-1$. Therefore,
$$\mathbb{Z}[\Phi_F]\simeq \mathbb{Z}\left\{\alpha_1,\dots,\alpha_{k-1},2l_k\right\}\simeq \left\{c_1l_1+\dots+c_kl_k:c_i\in \mathbb{Z}, c_1+\dots+c_k\equiv 0\pmod2\right\}$$
and $X^*(A)/\mathbb{Z}[\Phi_F]\simeq \mathbb{Z}/2\mathbb{Z}$, which is not free. By Corollary \ref{equivalent (B)}, Hypothesis (B) does not hold.

However, the spherical Hecke algebra of $U_{2k}$ is isomorphic to the spherical Hecke algebra of $U_{2k+1}$. Indeed, their relative Weyl groups and maximal split torus are isomorphic, and the Weyl group action is the same. By the previous subsection, we can see that $\mathcal H_K(G(F))$ is also a free polynomial algebra over the spherical Hecke algebra of its center.

\subsection{$\mathrm{GU}_n$ for odd $n$}

Let $n=2k+1$ be an odd integer, and $G:=\mathrm{GU}_n$ be the quasi-split unramified general unitary group corresponding to the field extension $E/F$. By definition, 
$$G(F)=\left\{g\in \GL_n(E):\bar{g}=\mu(g)\mathrm{Ad}(J_n)g^{-t},\mu(g)\in F^{\times}\right\}.$$
Fix the maximal torus
$$T(F)=\left\{\mathrm{diag}(a_1,\dots,a_k,b,\frac{N_{E/F}(b)}{\bar{a}_k},\dots,\frac{N_{E/F}(b)}{\bar{a}_1}):a_i,b\in E^{\times}\right\}$$
and the maximal split torus
$$A(F)=\left\{\mathrm{diag}(a_1,\dots,a_k,b,\frac{b^2}{a_k},\dots,\frac{b^2}{a_1}):a_i,b\in F^{\times}\right\}$$
contained in $T(F)$. We can see that $A\simeq \mathbb{G}_m^{k+1}$. Therefore, $X^*(A)\simeq \mathbb{Z}^{k+1}$. Let $l_1,\dots,l_{k},l_{k+1}$ denote the standard basis, where for any $a=\mathrm{diag}(a_1,\dots,a_k,b,\frac{b^2}{a_k},\dots,\frac{b^2}{a_1})\in A(F)$, $l_{k+1}(a)=b$ and $l_i(a)=a_i$ for $1\leq i\leq k$. Let $\alpha_i=l_i-l_{i+1}$ for $1\leq i\leq k$. Since the relative roots are simply the restrictions of the absolute roots to $A(F)$, we have
$$\mathbb{Z}[\Phi_F]\simeq \mathbb{Z}\left\{\alpha_1,\dots,\alpha_k\right\}$$
and $X^*(A)/\mathbb{Z}[\Phi_F]\simeq \mathbb{Z}[l_{k+1}]\simeq \mathbb{Z}$, which is free. Therefore, $G$ satisfies Hypothesis (B) and $\mathcal{H}_K(G(F))$ is a free polynomial algebra over the spherical Hecke algebra of its center.

\subsection{$\mathrm{GU}_n$ for even $n$}

Let $n=2k$ be an even integer, and $G:=\mathrm{GU}_n$ be the quasi-split unramified general unitary group corresponding to the field extension $E/F$. Fix the maximal torus
$$T(F)=\left\{\mathrm{diag}(a_1,\dots,a_k,\frac{b}{\bar{a}_k},\dots,\frac{b}{\bar{a}_1}):a_i\in E^{\times},b\in F^{\times}\right\}$$
and the maximal split torus
$$A(F)=\left\{\mathrm{diag}(a_1,\dots,a_k,\frac{b}{a_k},\dots,\frac{b}{a_1}):a_i,b\in F^{\times}\right\}$$
contained in $T(F)$. We can see that $A\simeq \mathbb{G}_m^{k+1}$. Therefore, $X^*(A)\simeq \mathbb{Z}^{k+1}$. Let $l_1,\dots,l_{k},l_{k+1}$ denote the standard basis, where for any $a=\mathrm{diag}(a_1,\dots,a_k,\frac{b}{a_k},\dots,\frac{b}{a_1})\in A(F)$, $l_{k+1}(a)=b$ and $l_i(a)=a_i$ for $1\leq i\leq k$. Let $\alpha_i=l_i-l_{i+1}$ for $1\leq i\leq k-1$. Since the relative roots are simply the restrictions of the absolute roots to $A(F)$, we have
$$\mathbb{Z}[\Phi_F]\simeq \mathbb{Z}\left\{\alpha_1,\dots,\alpha_{k-1},2l_k-l_{k+1}\right\}.$$
Note that 
$$\mathbb{Z}\left\{\alpha_1,\dots,\alpha_{k-1},2l_k-l_{k+1}\right\}\oplus\mathbb{Z}[l_k]\simeq \mathbb{Z}\left\{l_1,\dots,l_{k+1}\right\}=X^*(A).$$
Therefore, $X^*(A)/\mathbb{Z}[\Phi_F]\simeq \mathbb{Z}[l_{k}]\simeq \mathbb{Z}$, which is free. In other words, $G$ satisfies Hypothesis (B) and $\mathcal{H}_K(G(F))$ is a free polynomial algebra over the spherical Hecke algebra of its center.

\subsection{Summary of unitary group results}

\begin{prop} \label{unitary_sum}
Hypothesis \textup{(}B\textup{)} holds for the unramified unitary groups ${\rm U}_{2k+1}$ and ${\rm GU}_n$, but fails for ${\rm U}_{2k}$. Nevertheless, for all these groups, the spherical Hecke algebra is a free polynomial algebra over the spherical Hecke algebra of its center. For ${\rm U}_{2k+1}$ and ${\rm GU}_n$, the conclusions of Theorem \ref{main_general} and Theorem \ref{twisted_char_general} hold. For ${\rm U}_{2k}$, we do not have the same concrete description of the polynomial generators.
\end{prop}

\end{document}